\documentclass[11pt]{amsart}

\usepackage[T1]{fontenc}
\usepackage{lmodern}
\usepackage{amsmath,amssymb,amsthm,mathtools}
\usepackage{booktabs,array,longtable,multirow}
\usepackage{graphicx}
\usepackage{enumitem}
\usepackage[expansion=false]{microtype}
\usepackage[hidelinks,bookmarks=false]{hyperref}
\hypersetup{pdftitle={Planes meeting the Segre variety in PG(8,q) and containing a non-symmetric line},pdfauthor={Francesco Ghiandoni and Michel Lavrauw},pdfsubject={Orbit classification over finite fields of odd order}}
\usepackage[nameinlink,capitalise]{cleveref}
\usepackage{xcolor}
\usepackage{pdflscape}

\setlist{nosep}
\allowdisplaybreaks
\newcommand{\F}{\mathbb F}
\newcommand{\fq}{\mathbb F_q}
\newcommand{\PG}{\operatorname{PG}}
\newcommand{\PGL}{\operatorname{PGL}}
\newcommand{\GL}{\operatorname{GL}}
\newcommand{\Seg}{\operatorname{Seg}}
\newcommand{\Sym}{\operatorname{Sym}}
\newcommand{\rk}{\operatorname{rk}}
\newcommand{\RD}{\operatorname{RD}}
\newcommand{\LOD}{\operatorname{LOD}}
\newcommand{\Sg}{\mathcal S_{2,2}}
\newcommand{\Sec}{\sigma_2(\Sg)}
\newcommand{\cC}{\mathcal C}
\newcommand{\smallmat}[1]{\left(\begin{smallmatrix}#1\end{smallmatrix}\right)}

\newtheorem{theorem}{Theorem}[section]
\newtheorem{proposition}[theorem]{Proposition}
\newtheorem{lemma}[theorem]{Lemma}
\newtheorem{corollary}[theorem]{Corollary}
\theoremstyle{definition}
\newtheorem{remark}[theorem]{Remark}

\usepackage[a4paper,margin=25mm]{geometry}
\newcommand{\nuplane}{\boldsymbol\nu}
\newcommand{\supp}{\operatorname{supp}}

\title[Planes containing a non-symmetric line]{Planes meeting the Segre variety in $\PG(8,q)$\\and  containing a non-symmetric line}
\author{Francesco Ghiandoni}
\author{Michel Lavrauw}
\address{University of Primorska, Slovenia}
\begin{document}
\raggedbottom
\begin{abstract}
Let $G$ be the stabiliser of the Segre variety $\mathcal S_{2,2}$ in $\PGL(9,q)$, $q$ odd. It is known that there are fourteen $G$-orbits of lines in $\PG(8,q)$, three of which admit no symmetric representative. We classify the planes meeting $\mathcal S_{2,2}$ that contain a line from one of these three orbits.
We determine and give a geometric description of the non-symmetric line stabilisers,   prove that there are exactly 25 $G$-orbits of such planes, and provide matrix representatives and rank distributions for each orbit.
\end{abstract}
\maketitle
\vspace{-\baselineskip}
\section{Introduction}
Let $V$ and $W$ be three-dimensional vector spaces over the finite field $\F_q$ of order $q$.
The rank-one points of $\PG(V\otimes W)$ form the Segre variety
$\Sg=\Seg(\PG(V)\times\PG(W))$. Its stabiliser in the projective
linear group is the wreath product
\[
G=(\PGL(V)\times\PGL(W))\rtimes\langle\tau\rangle,
\]
where $\tau$ interchanges the factors. We write
$G^+=\PGL(V)\times\PGL(W)$ for the subgroup preserving the two factors.
Choosing bases identifies $V\otimes W$
with the space of $3\times3$ matrices $M_3(q)$, and $G$ acts by
$[M]\mapsto[AMB^{\mathsf T}]$ and transposition.

The classification of lines in this space follows from the classification
of $2\times3\times3$ tensors by Lavrauw and Sheekey
\cite{LavrauwSheekey2015}. We use their labels $o_4,\ldots,o_{17}$ for the $G$-orbits of lines.
Lavrauw and Popiel \cite{LavrauwPopiel2020} determined which of these line
orbits have symmetric representatives and classified the line-orbits in the symmetric space of the corresponding Veronese variety. In this paper, a \emph{non-symmetric line} means a line belonging
to one of the non-symmetric line orbits $o_4,o_7$ or $o_{11}.$ In particular, it is an orbit property,
not a property of a particular choice of matrix coordinates.

In this paper we give a full classification of the $G$-orbits on  the following $G$-invariant set:
\begin{eqnarray}\label{eqn:N}
    \mathcal N=\{\pi\subseteq\PG(8,q):\dim\pi=2,
\ \pi\cap\Sg\ne\varnothing,
\ \pi\text{ contains a non-symmetric line}\},
\end{eqnarray}
for $q$ odd.
Our results have immediate implications for tensor and matrix spaces. A plane
$\PG(U)$ corresponds to the first contraction space of a 1-concise tensor in
$E\otimes V\otimes W$, with $\dim E=3$. 
See
e.g. \cite{LavrauwSheekey2015,Lavrauw2013,LavrauwSheekey2022} for the geometric use of
contraction spaces, and 
\cite{Landsberg2012,KoldaBader2009}
for tensor rank and decomposition.
For connections with matrix spaces, semifields, and linear rank-metric codes, see
\cite{Delsarte1978,Lavrauw2013,ByrneNeriRavagnaniSheekey2019,Sheekey2019}.

Note that the intersection condition in the definition of the set $\mathcal N$ is automatic for the types $o_4$ and $o_7$,
but must be imposed for $o_{11}$. 

The following theorem summarizes the main result of this paper.

\begin{theorem}\label{thm:main}
Let $q$ be odd. The set $\mathcal N$ consists of twenty-five $G$-orbits:
\begin{enumerate}[label=\textup{(\roman*)}]
\item seven orbits containing a line in $o_4$, given in Table~\ref{tab:o4};
\item seventeen orbits containing a line in $o_7$ and no line in $o_4$:
four in Table~\ref{tab:o7-degenerate}, twelve represented by the chosen
cases of Table~\ref{tab:o7-12}, and the plane in
\eqref{eq:o7-rd-1qq2-rep};
\item one orbit containing a line in $o_{11}$, but
containing no line in $o_4$ or $o_7$, represented by $\Lambda_{11,7}$ in
Table~\ref{tab:o11}.
\end{enumerate}
There are twenty-one orbits containing an $o_7$-line, four of which occur
in \textup{(i)}. There are seven orbits meeting $\Sg$ and containing an
$o_{11}$-line, six of which occur in \textup{(ii)}.
\end{theorem}

The corresponding problem for planes in $\PG(5,q)$, $q$ odd, meeting the
Veronese surface was solved in \cite{LavrauwPopielSheekey2020};
line-orbit distributions and stabilisers were determined in
\cite{LavrauwPopielSheekey2022}. The even-characteristic case was solved in \cite{AlnajjarineLavrauw2025}. Here we work in the ambient
space $\PG(8,q)$ of the Segre variety and assume throughout that $q$ is odd.
Planes contained in the span of a proper sub-Segre variety are
identified with the orbits determined in \cite{LavrauwSheekey2017}.

\section{Preliminaries}\label{sec:prelim}
Let $V$ and $W$ be three-dimensional vector spaces over $\F_q$.
We denote by $\Seg$ the Segre embedding
\[
\Seg:\PG(V)\times\PG(W)\longrightarrow\PG(V\otimes W),
\qquad ([u],[w])\longmapsto [u\otimes w].
\]
Its image is the Segre variety
$\Sg=\Seg(\PG(V)\times\PG(W))$. Since $\dim_{\F_q}(V\otimes W)=9$, we identify
$\PG(V\otimes W)$ with $\PG(8,q)$. We refer to $\PG(V)$ and $\PG(W)$ as the first and second factors,
respectively.
Throughout, $q$ is an odd prime power. 
Let $p_1,p_2,p_3,p_4$ be the standard frame of $\PG(2,q)$ corresponding to the basis $e_1,e_2,e_3$ of $\F_q^3.$
We will also use the letters $p,s,t$ to denote points of $\PG(2,q)$, while $u,w$ will denote vectors in $\F_q^3$. 
We use standard terminology for finite projective spaces and quadrics as in
\cite[pp.~1--56, 143--221]{HirschfeldThas2016}.  Choosing bases of $V$ and $W$ identifies $V\otimes W$ with
$M_3(q)$ by sending $u\otimes w$ to $uw^{\mathsf T}$.
Accordingly, we identify $\PG(V\otimes W)$ with $\PG(M_3(q))$. We will use both notations from now on.
In coordinates, this identification is given by
\[
P=[x_0:x_1:\cdots:x_8]
\longleftrightarrow
[M_P],
\qquad
M_P=
\begin{pmatrix}
x_0 & x_1 & x_2\\
x_3 & x_4 & x_5\\
x_6 & x_7 & x_8
\end{pmatrix}.
\]
The matrix representing a projective point is determined up to multiplication by a nonzero scalar. Its rank is therefore well defined, and the rank-one points are precisely the points of $\Sg$.
We use this matrix model throughout; see also
\cite{LavrauwSheekey2015,LavrauwPopiel2020}.

The same identification applies to projective subspaces.
If $\pi=\PG(U)$ has projective dimension $k$ and
$A_0,\ldots,A_k$ is a basis of the corresponding matrix space $U$,
then
\[
\pi=
\left\{
\left[\sum_{i=0}^{k}t_iA_i\right]:
[t_0:\cdots:t_k]\in\PG(k,q)
\right\}.
\]
This gives a matrix representation of $\pi$.
Changing the basis of $U$ induces an invertible linear change of
the parameters and leaves the represented projective subspace unchanged.

Let $\Sym_3(q)=\{M\in M_3(q):M=M^{\mathsf T}\}$.
This is a six-dimensional vector subspace of $M_3(q)$, whose
projectivisation
$\Sigma_{\mathrm{sym}}=\PG(\Sym_3(q))$
is a linear subspace isomorphic to $\PG(5,q)$, meeting the Segre variety in the quadratic Veronese surface $\Sigma_{\mathrm{sym}}\cap\Sg$; see
\cite{LavrauwPopielSheekey2020}.
Explicitly, the embedding of $\PG(5,q)$ into $\PG(8,q)$ is given by
\[
[a:b:c:d:e:f]
\longmapsto
[a:b:c:b:d:e:c:e:f].
\]
Thus $\Sigma_{\mathrm{sym}}$ is defined by
$x_1=x_3$, $x_2=x_6$ and $x_5=x_7$.

A projective subspace $\pi=\PG(U)$ admits a \emph{symmetric representative}
if $g(\pi)\subseteq\Sigma_{\mathrm{sym}}$ for some $g\in G$.

\subsection{Support varieties and their invariants}\label{subsec:support}
Let $\pi=\PG(U)$ be a nonempty  subspace of $\PG(V \otimes W)$. Its \emph{support
variety} is the smallest sub-Segre variety of $\Sg$ whose span contains
$\pi$.
Also, for a nonzero matrix space $U$, put
\[
V_U=\supp_1(U)=\sum_{M\in U}\operatorname{im}M,\qquad
W_U=\supp_2(U)=\sum_{M\in U}\operatorname{im}M^{\mathsf T}.
\]
The following lemma follows immediately from the above definitions.
\begin{lemma}\label{lem:min-support}
The spaces $V_U,W_U$ are the unique smallest subspaces for which
$U\subseteq V_U\otimes W_U$. The support variety of $\pi=\PG(U)$ is
$\Seg(\PG(V_U)\times\PG(W_U))$.
\end{lemma}

We call $V_U$ and $W_U$, or equivalently $\PG(V_U)$ and $\PG(W_U)$, the \emph{first} and \emph{second support} of $\pi$, respectively.
Put $d_1=\dim V_U$ and $d_2=\dim W_U$. The support variety of $\pi=\PG(U)$ is  $\mathcal S_{d_1-1,d_2-1}$. Its \emph{type} $(d_1,d_2)$ is a geometric invariant under $G$, up to interchange of the two factors; in particular, the set $\{d_1,d_2\}$ is $G$-invariant. In the remainder of the paper, to indicate that a subspace $\pi$ has support variety  $\mathcal S_{d_1-1,d_2-1}$, we say that $\pi$ has support $(d_1,d_2)$, or $d_1\times d_2$ support. We also say that $\pi$ has \emph{full support} if $(d_1,d_2)=(3,3)$.
Equivalently, $\pi$ is not contained in the span of any proper sub-Segre
variety of $\Sg$. Otherwise it has \emph{non-full support}.

A rank-two point has support $(2,2)$, whereas a line consisting entirely of rank-two points may have support $(2,2)$, $(2,3)$, $(3,2)$, or $(3,3)$.
Thus full support is not a statement that a subspace contains a rank-three
point. Further incidences between supports, fixed points and generator lines
are geometric invariants as well.

\subsection{Support quadrics and polar projectivities}\label{subsec:quadrics}
Let $R=[M]$ have rank two. Its first and second supports, $\ell_R^{(1)}=\PG(\operatorname{im}M)$ and $\ell_R^{(2)}=\PG(\operatorname{im}M^{\mathsf T})$, are lines. They determine the quadric
\[
Q(R)=\Seg(\ell_R^{(1)}\times \ell_R^{(2)})\cong Q^+(3,q),\qquad
R\in\langle Q(R)\rangle\setminus Q(R).
\]
This is the unique sub-Segre  $\cong \mathcal S_{1,1}$ whose solid contains $R.$
This is the support hyperbolic quadric used in
\cite[Lemma 2.4]{LavrauwSheekey2015}.
The lines in its two reguli are
\[
g_s=\Seg(s\times \ell_R^{(2)})\quad(s\in \ell_R^{(1)}),\qquad
h_t=\Seg(\ell_R^{(1)}\times t)\quad(t\in \ell_R^{(2)}).
\]
The tangent plane of $Q(R)$ at $P=\Seg(s\times t)\in Q(R)$  is
$\langle g_s,h_t\rangle$, which in what follows will be denoted by $T_{s,t}(R)$ or $T_P(R).$

Since $q$ is odd, the quadric $Q(R)$ defines a
nondegenerate polarity $\rho$.
We use the classical correspondence between nonsingular plane
sections of a hyperbolic quadric and projectivities between its two
reguli (see \cite[p.~426]{BambergPenttila2023} for the real case).
The following lemma combines this correspondence with the standard
properties of the polarity of a quadric over a finite field
\cite[Section~1.3 and Theorem~1.51]{HirschfeldThas2016}.

\begin{lemma}\label{lem:polar-projectivity} The polar plane $R^\rho$ meets $Q(R)$ in a nonsingular conic, which is the graph of a projectivity $\varphi_R:\ell_R^{(1)}\to \ell_R^{(2)}$. Moreover, \begin{equation}\label{eq:tangent-projectivity} R\in T_{s,t}(R)\quad\Longleftrightarrow\quad\varphi_R(s)=t. \end{equation} For fixed  lines $\ell^{(1)},\ell^{(2)}$ defining $Q=\Seg(\ell^{(1)} \times \ell^{(2)})$, the map $R\mapsto\varphi_R$ is a bijection between the rank-two points in $\langle Q\rangle$ and the projectivities between the two lines. If an element $g \in G$ preserves the order of the factors and induces $(h_1,h_2)$ on the support lines, its action on the corresponding projectivities is $\varphi_R\mapsto h_2\varphi_Rh_1^{-1}$. \end{lemma}

A useful interpretation of \eqref{eq:tangent-projectivity} is that for each
$s\in \ell_R^{(1)}$, the plane $\langle g_s,R\rangle$ is the unique tangent plane
along that generator which contains $R$: it is tangent at
$\Seg(s\times\varphi_R(s))$. Thus a group fixing $s$ and one or two points
of $\ell_R^{(2)}$ fixes the corresponding tangent planes. Whether $R$ belongs to
each of these planes is precisely the incidence condition used below.

\subsection{Planes and their invariants}
Let $\pi=\PG(U)$, where $U=\langle A_0,A_1,A_2\rangle_{\F_q}$ is a
three-dimensional subspace of $M_3(q)$. Its points are represented by
$M_\pi(x,y,z)=xA_0+yA_1+zA_2$, for $[x:y:z]\in\PG(2,q)$.
The \emph{rank distribution} of $\pi$ is
$\RD(\pi)=[r_1(\pi),r_2(\pi),r_3(\pi)]$, where $r_i(\pi)$ counts
its points of rank $i$ \cite[Definition 2.5]{LavrauwSheekey2015}.
Following \cite{LavrauwPopielSheekey2022}, we also use the
\emph{line-orbit distribution}, here with respect to the full group $G$:
$\LOD(\pi)=(n_4(\pi),\ldots,n_{17}(\pi))$, where $n_i(\pi)$ counts
the lines of $\pi$ in $o_i$. Both distributions are preserved by $G$.

The secant variety $\Sec$ consists of the points represented by matrices
of rank at most two and has equation $\det M=0$; see
\cite{Landsberg2012,Harris1992}. If $f_\pi=\det M_\pi$ is not the
zero polynomial, its restriction to $\pi$ defines the determinantal cubic
\begin{equation}\label{eq:det-cubic}
C_\pi:\quad f_\pi(x,y,z)=\det M_\pi(x,y,z)=0.
\end{equation}
Thus $C_\pi=\pi\cap\Sec$, and
$|C_\pi(\F_q)|=r_1(\pi)+r_2(\pi)$. If $g\in G$ maps $\pi$ to $\pi'$, then $C_\pi$ and $C_{\pi'}$ are projectively
equivalent over $\F_q$. The converse is false in general; the cubic is therefore
an important, but not complete, $G$-invariant.
Also, every rank-one point of $\pi$ is a singular point of this
cubic; see 
\cite[Lecture 9]{Harris1992}. If $f_\pi\equiv0$, the whole plane
lies in $\Sec$, and we record this separately.
A change of basis of $U$ acts on the variables by
$\GL(3,q)$, while left and right multiplication change the determinant
by a nonzero scalar.
Consequently, the projective type of $C_\pi$, including its decomposition and the multiplicities, degrees, and configurations of its components, is preserved by $G$.

We take the following representatives of the non-symmetric line types:
\begin{equation}\label{eq:three-nonsym-lines}
\ell_4:\begin{pmatrix}x&y&0\\0&0&0\\0&0&0\end{pmatrix},\quad
\ell_7:\begin{pmatrix}y&0&x\\0&y&0\\0&0&0\end{pmatrix},\quad
\ell_{11}:\begin{pmatrix}x&y&0\\0&x&y\\0&0&0\end{pmatrix}.
\end{equation}
Their rank distributions are $[q+1,0,0]$, $[1,q,0]$ and $[0,q+1,0]$.
To distinguish the $G$-orbits of lines, we first use their rank distributions and then their support types to separate the cases having the same distribution. For example, among lines with rank distribution $[1,q,0]$, the support dimensions distinguish $o_6$, with $(d_1,d_2)=(2,2)$, from $o_7$, with $(d_1,d_2)=(2,3)$ up to interchange. For constant-rank-two lines, the possibilities are $o_{10}$, $o_{11}$, and $o_{12}$, with support dimensions $(2,2)$, $(2,3)$, and $(3,3)$, respectively, up to interchange. These facts follow from the canonical line forms in \cite{LavrauwSheekey2015,LavrauwPopiel2020}; see Table~\ref{tab:lines}, where the fourteen $G$-orbits of lines described in \cite{LavrauwSheekey2015} are summarised together with their geometric invariants. 

The geometric descriptions in Table~\ref{tab:lines} are deduced from the proof
of the classification in Lavrauw and Sheekey~\cite{LavrauwSheekey2015}.
We use the following notation.
The points occurring in each description belong to the line $\ell$.
We write $P=\Seg(p,t)$ for a rank-one point, where $p$ and $t$ belong
to the first and second factors, respectively. The letters $R,S$ denote
distinct rank-two points, and $X$ denotes a rank-three point.

For $o_{12},o_{13},o_{14}$, choose distinct rank-two points $R,S$ on $\ell$.
Since $\ell=\langle R,S\rangle$ has full support,
$\ell_R^{(i)}\ne\ell_S^{(i)}$ for $i=1,2$.
The two distinct lines in each factor meet in a unique point.
Hence $Q(R)\cap Q(S)=\{Z\}$, where $Z=\Seg(p,t)$.

For $o_9,o_{15},o_{16}$, choose coordinates in the two factors such that
$X=[I_3]$. This is possible since $X$ has rank three.
Following Lavrauw and Sheekey \cite{LavrauwSheekey2015}, we use the duality between the two Segre factors
induced by the standard inner product.
For a point $p=[u]$ in the first factor,
$p^\perp=\{[w]:w^{\mathsf T}u=0\}$ is a line in the second.
For a line $a$ in the first factor, $a^\perp$ is the unique point in the
second factor orthogonal to every point of $a$.
For $o_{15},o_{16}$, $R$ is the unique rank-two point of $\ell$.

An asterisk marks an orbit with no symmetric representative.

\begin{longtable}{c c c c >{\raggedright\arraybackslash}p{3.3cm}}
\caption{The fourteen $G$-orbits of lines, using the labels of
\cite{LavrauwSheekey2015}. Supports are listed up to interchange.
An asterisk marks an orbit without a symmetric representative
\cite{LavrauwPopiel2020}.}\label{tab:lines}\\
\toprule Orbit & Matrix representation & $\RD$ & Support & Geometric description\\\midrule\endfirsthead
\toprule Orbit & Matrix representation & $\RD$ & Support & Geometric description\\\midrule\endhead
$o_4^*$ & $\begin{psmallmatrix}x&y&0\\0&0&0\\0&0&0\end{psmallmatrix}$ & $[q+1,0,0]$ & $1\times2$ & Generator of $\Sg$\\[2mm]
$o_5$ & $\begin{psmallmatrix}x&0&0\\0&y&0\\0&0&0\end{psmallmatrix}$ & $[2,q-1,0]$ & $2\times2$ & Secant of its support quadric\\[2mm]
$o_6$ & $\begin{psmallmatrix}x&y&0\\y&0&0\\0&0&0\end{psmallmatrix}$ & $[1,q,0]$ & $2\times2$ & Tangent of its support quadric\\[2mm]
$o_7^*$ & $\begin{psmallmatrix}y&0&x\\0&y&0\\0&0&0\end{psmallmatrix}$ & $[1,q,0]$ & $2\times3$ & $\ell=\langle P,R\rangle$, with $p\in\ell_R^{(1)}$ and $t\notin\ell_R^{(2)}$\\[2mm]
$o_8$ & $\begin{psmallmatrix}x&0&0\\0&y&0\\0&0&y\end{psmallmatrix}$ & $[1,1,q-1]$ & $3\times3$ & $\ell=\langle P,R\rangle$, with $p\notin\ell_R^{(1)}$ and $t\notin\ell_R^{(2)}$\\[2mm]
$o_9$ & $\begin{psmallmatrix}y&0&x\\0&y&0\\0&0&y\end{psmallmatrix}$ & $[1,0,q]$ & $3\times3$ & $\ell=\langle P,X\rangle$, where $P=\Seg(p,t)$ and $t\in p^\perp$\\[2mm]
$o_{10}$ & $\begin{psmallmatrix}x&y&0\\vy&x&0\\0&0&0\end{psmallmatrix}$ & $[0,q+1,0]$ & $2\times2$ & External to its support quadric\\[2mm]
$o_{11}^*$ & $\begin{psmallmatrix}x&y&0\\0&x&y\\0&0&0\end{psmallmatrix}$ & $[0,q+1,0]$ & $2\times3$ & Disjoint from $\Sg$; contained in the span of a sub-Segre of type $\mathcal S_{1,2}$, but in no span of one of type $\mathcal S_{1,1}$\\[2mm]
$o_{12}$ & $\begin{psmallmatrix}x&0&y\\0&x&0\\0&y&0\end{psmallmatrix}$ & $[0,q+1,0]$ & $3\times3$ & $R\in T_Z(R)$ and $S\in T_Z(S)$\\[2mm]
$o_{13}$ & $\begin{psmallmatrix}x&y&0\\0&x&0\\0&0&y\end{psmallmatrix}$ & $[0,2,q-1]$ & $3\times3$ & Exactly one of $R\in T_Z(R)$, $S\in T_Z(S)$ holds\\[2mm]
$o_{14}$ & $\begin{psmallmatrix}x&0&0\\0&x+y&0\\0&0&y\end{psmallmatrix}$ & $[0,3,q-2]$ & $3\times3$ & $R\notin T_Z(R)$ and $S\notin T_Z(S)$\\[2mm]
$o_{15}$ & $\begin{psmallmatrix}x&y&0\\vy&x&0\\0&0&x\end{psmallmatrix}$ & $[0,1,q]$ & $3\times3$ & $(\ell_R^{(1)})^\perp\notin\ell_R^{(2)}$\\[2mm]
$o_{16}$ & $\begin{psmallmatrix}x&y&0\\0&x&y\\0&0&x\end{psmallmatrix}$ & $[0,1,q]$ & $3\times3$ & $(\ell_R^{(1)})^\perp\in\ell_R^{(2)}$\\[2mm]
$o_{17}$ & $\begin{psmallmatrix}x&y&0\\0&x&y\\\alpha y&\beta y&x+\gamma y\end{psmallmatrix}$ & $[0,0,q+1]$ & $3\times3$ & External to $\Sec$\\
\bottomrule
\end{longtable}
In Table~\ref{tab:lines}, $v\in \fq$ is nonsquare and $t^3+\gamma t^2-\beta t+\alpha$ is irreducible over $\F_q$.
The two line orbits $o_{15}$ and $o_{16}$ have the same rank distribution and the same support variety, namely $\Sg$. Thus, rank distribution and support type suffice to distinguish the five line orbits $o_6$, $o_7$, $o_{10}$, $o_{11}$, and $o_{12},$  but they do not form a complete set of invariants for $G$-orbits of lines.

\section{Planes containing a line in $o_4$}\label{sec:o4}

A line of type $o_4$ is a line contained in $\Sg$.
%, i.e. a line of the form $\Seg(s\times\ell)$ or $\Seg(\ell\times s)$. 
In this section, we prove that there are seven $G$-orbits of planes containing a line of type $o_4$. A representative is given in the second column of Table~\ref{tab:o4}.

\begin{table}[ht]
\centering
\small
\begin{tabular}{c c c}
\toprule
& Representative & $\RD$\\
\midrule $\Pi_{4,1}$ & $\begin{psmallmatrix}x&y&z\\0&0&0\\0&0&0\end{psmallmatrix}$
& $[q^2+q+1,0,0]$\\[2mm] $\Pi_{4,2}$ & $\begin{psmallmatrix}x&y&0\\z&0&0\\0&0&0\end{psmallmatrix}$
& $[2q+1,q^2-q,0]$\\[2mm] $\Pi_{4,3}$ & $\begin{psmallmatrix}x&y&0\\0&z&0\\z&0&0\end{psmallmatrix}$
& $[q+1,q^2,0]$\\[2mm] $\Pi_{4,4}$ & $\begin{psmallmatrix}x&y&0\\0&0&z\\0&0&0\end{psmallmatrix}$
& $[q+2,q^2-1,0]$\\[2mm] $\Pi_{4,5}$ & $\begin{psmallmatrix}x&y&z\\0&z&0\\0&0&0\end{psmallmatrix}$
& $[q+1,q^2,0]$\\[2mm] $\Pi_{4,6}$ & $\begin{psmallmatrix}x&y&0\\0&0&z\\z&0&0\end{psmallmatrix}$
& $[q+1,q,q^2-q]$\\[2mm] $\Pi_{4,7}$ & $\begin{psmallmatrix}x&y&z\\0&z&0\\z&0&0\end{psmallmatrix}$
& $[q+1,0,q^2]$\\
\bottomrule
\end{tabular}
\caption{The seven $G$-orbits of planes containing a line of type $o_4$.}
\label{tab:o4}
\end{table}

\begin{proposition}\label{prop:o4-seven}
The planes containing a line of type $o_4$ form seven $G$-orbits, represented by
Table~\ref{tab:o4}.
\end{proposition}
\begin{proof}
Consider the representative $\ell_4 \in o_4$ as in \eqref{eq:three-nonsym-lines}. Put $h=\langle p_1,p_2\rangle$ in the second factor.
Then $\ell_4=\Seg(p_1\times h)$, and
$G_{\ell_4}=\PGL(V)_{p_1}\times\PGL(W)_h$.
The two factors act independently. The unique maximal subspace of  $\Sg$
containing $\ell_4$ is the
plane
$\mu=\Seg(p_1\times\PG(W))$.
If every point of $\pi$ has rank one, then $\pi=\mu$, giving $\Pi_{4,1}$.

Suppose first that the plane $\pi$ has support variety contained in a sub-Segre variety  $\mathcal S_{2,1}$. This implies that the second support of $\pi$ is the line $h$.
If the support variety is a quadric $\mathcal S_{1,1}$, then $\pi$ is a tangent plane, giving $\Pi_{4,2}$. 
If the support variety of $\pi$ is $\mathcal S_{2,1}$, then consider a rank-two point $R$ outside $\ell_4$. Such a point exists
since $\pi$ does not lie on its support variety, and all its points have rank at most two.
The line $\ell_R^{(1)}$ avoids $p_1$. The group $G_{\ell_4}$ acts transitively in the first factor
on these lines and induces the full projective group on each of them.
The second factor of $G_{\ell_4}$ induces the full projective group on $h$.
Thus $G_{\ell_4,Q(R)}$ acts transitively on the projectivities between
$\ell_R^{(1)}$ and $\ell_R^{(2)}$. By Lemma~\ref{lem:polar-projectivity},
all rank-two points with these support lines are equivalent under
$G_{\ell_4,Q(R)}$, yielding the representative $\Pi_{4,3}$.

Suppose next that the plane $\pi$ has support variety a sub-Segre variety $\mathcal S_{1,2}$. Let
$R$ be a rank-two point of $\pi$ outside $\ell_4$. Now $\ell_4\subset \pi$ implies  $p_1\in\ell_R^{(1)}$ and $\ell_R^{(2)}\ne h$.
Put $t=\ell_R^{(2)}\cap h$. On these two lines, the stabiliser $G_{\ell_4,Q(R)}$ induces the full stabilisers of $p_1$ and $t$ on the first and second factors, respectively.
There are two orbits of projectivities: those sending $p_1$ to $t$,
and those sending it to a point in $\ell_R^{(2)} \setminus \{t\}$.
By \eqref{eq:tangent-projectivity}, these are exactly
$R\in T_{p_1,t}(R)$ and $R\notin T_{p_1,t}(R)$.
They give $\Pi_{4,5}$ and $\Pi_{4,4}$.
These two planes represent the plane orbits labelled $o_9$ and $o_8$,
respectively, in \cite[Theorem~3.2, Table~3]{LavrauwSheekey2017}.

It remains to consider the full-support case, that is, when the support variety of \(\pi\) is $\Sg.$ If a rank-two point $R$ exists
outside $\ell_4$, then $p_1\notin\ell_R^{(1)}$ and
$\ell_R^{(2)}\ne h$. We may take these lines to be
$\langle p_2,p_3\rangle$ and $\langle p_1,p_3\rangle$.
The induced groups are the full projective group on the first line
and the full stabiliser of its intersection with $h$ on the second.
They act independently, and the first group  is transitive on the
projectivities between the two lines. This gives $\Pi_{4,6}$.

Finally suppose that no rank-two point occurs outside $\ell_4;$ that is $\pi=\langle \ell_4, R\rangle,$ with $\rk(R)=3$ and $\RD(\pi)=[q+1,0,q^2].$  
Choose a matrix representative
$M_R=e_1w^{\mathsf T}+N$, where the first row of $N$ is zero.
Since $M_R$ is invertible, $N$ has rank two.
Put $S=[N]$. Then
$\ell_S^{(1)}=\langle p_2,p_3\rangle$.
We claim that $\ell_S^{(2)}=h$.

Let $H=\langle e_1,e_2\rangle$ and let $J$ be the row space of $N$.
If $J\ne H$, then $H+J=W$.
Hence there is a vector $w'\in H$ such that $w+w'\in J$.
The matrix $e_1(w')^{\mathsf T}$ belongs to the vector space
corresponding to $\ell_4$, so $M_R+e_1(w')^{\mathsf T}$
represents a point of $\pi$ outside $\ell_4$.
Its first row belongs to $J$, and its other two rows are independent.
It therefore has rank two, a contradiction.
Thus $J=H$, proving $\ell_S^{(2)}=h$.
Full support therefore requires $w\notin\langle e_1,e_2\rangle$. Since $G_{\ell_4}$ acts transitively on the points of the second factor outside $h$, we may normalise $w$ to $e_3$. The resulting plane is equivalent to $\Pi_{4,7}$. 

Since planes with different rank distributions lie in different $G$-orbits, it remains to separate $\Pi_{4,5}$ and $\Pi_{4,3}$, which have the same rank distribution. Each contains a unique line in $o_4$. In the former, the $o_4$-line lies in a maximal subspace of a sub-Segre variety of type $\mathcal S_{1,2}$ corresponding to the $\PG(2,q)$-factor; in the latter, the $o_4$-line lies in a maximal subspace of a sub-Segre variety of type $\mathcal S_{2,1}$ corresponding to the $\PG(1,q)$-factor. This incidence property is preserved under the action of $G$, and hence $\Pi_{4,3}$ and $\Pi_{4,5}$ are not equivalent. The statement follows.
\end{proof}

\begin{lemma}[The $o_4$--$o_7$ overlap]\label{lem:o4-o7-overlap}
Exactly four orbits in Table~\ref{tab:o4} contain an $o_7$-line:
$\Pi_{4,3}$, $\Pi_{4,4}$, $\Pi_{4,5}$ and $\Pi_{4,6}$.
The number of $o_7$-lines in these planes is  $q(q+1)$, $q^2-1$, $q^2$ and $1$, respectively.
\end{lemma}
\begin{proof}
We determine the partial line-orbit distribution $[n_6,n_7,n_{11},n_{12}]$ for each of the planes in question. Every line meets the line $\ell_4 \in o_4$, given by $z=0$ in the matrix representation as in Table \ref{tab:o4},
in a rank-one point, so there are no lines of type $o_{11}$ or $o_{12}$ in these planes.

A plane of type $\Pi_{4,1}$ lies on $\Sg$, so $[n_6,n_7]=[0,0]$. 

A plane of type $\Pi_{4,2}$ is a tangent plane to its support quadric and so $[n_6,n_7]=[q-1,0]$, and the plane has rank distribution 
$[2q+1,q^2-q,0]$.

In $\Pi_{4,3}$  the rank-one locus coincides with the line $\ell_4$ given by $z=0$.
The other lines all have rank distribution
$[1,q,0]$ and support variety $\mathcal{S}_{2,1}$. Hence $[n_6,n_7]=[0,q^2+q]$.

In $\Pi_{4,4}$ the nonzero minors are $xz,yz$, so the rank-one
locus consists of $z=0$ and $[0:0:1]$.
The $q+1$ lines through this point are secants.
The other lines, apart from $z=0$, are represented by matrices whose rows span $W$, and whose columns span $\langle e_1,e_2\rangle$.
They all have type $o_7$, giving $[n_6,n_7]=[0,q^2-1]$.

In $\Pi_{4,5}$ the nonzero minors are $xz$ and $-z^2$, so the
rank-one locus is again $z=0$.
On each of the $q$ lines $x=az$ the second support is
$\langle p_2,[ae_1+e_3]\rangle$, while the first support is
$\langle p_1,p_2\rangle$. Thus these lines have type $o_6$.
The remaining $q^2$ lines have support $(2,3)$ and type $o_7$.

For $\Pi_{4,6}$ the determinant is $yz^2$. Besides $\ell_4:z=0$, the only other linear component of $C_{\Pi_{4,6}}$ is the line $y=0$. 
It has one rank-one point and
support $(3,2)$, so it has type $o_7$. Its $q$ points with $z\ne0$
are all the rank-two points of the plane. 

For $\Pi_{4,7}$ the determinant
is $-z^3$, and every point outside $\ell_4$ has rank three.
\end{proof}

\begin{remark}\label{rem:o4-counts}
The previous proof gives, in the order of Table~\ref{tab:o4},
$[n_6,n_7,n_{11},n_{12}]=[0,0,0,0],[q-1,0,0,0],
[0,q(q+1),0,0],[0,q^2-1,0,0],[q,q^2,0,0],[0,1,0,0],[0,0,0,0]$.
These are the first seven entries in the final column of
Table~\ref{tab:master}.
\end{remark}

\section{Planes containing a line in $o_7$}\label{sec:o7}

We now classify planes containing a line of type $o_7$. In view of
Lemma~\ref{lem:o4-o7-overlap}, the four plane orbits which also contain an
$o_4$-line have already been classified. Throughout this section we therefore
impose the assumption
\begin{equation}\label{eq:o7-no-o4}
\pi\supseteq\ell_7,
\qquad
\pi\text{ contains no line of type }o_4.
\end{equation}

\subsection{The four orbits with non-full support}
The support variety of $\ell_7$ is
$\Seg(\ell^{(1)}\times\PG(W))$, where $\ell^{(1)}=\langle p_1,p_2\rangle$ in
the first factor. A plane through $\ell_7$ with non-full support must
therefore lie in the span of the support variety of $\ell_7$. Applying the classification of planes in
$\PG(\F_q^2\otimes\F_q^3)$ from \cite{LavrauwSheekey2017},
and excluding planes containing a line in $o_4$, four cases remain.

\begin{table}[ht]
\centering
\small
\begin{tabular}{c c c c}
\toprule
& representative & $\RD$ & nonzero entries of $\LOD$\\
\midrule $\Pi_{7,1}$ & $\begin{psmallmatrix}y&0&x\\z&y&0\\0&0&0\end{psmallmatrix}$
& $[2,q^2+q-1,0]$
& $n_5=1,\ n_6=1,\ n_7=2q-1,\ n_{11}=q(q-1)$\\[2mm] $\Pi_{7,2}$ & $\begin{psmallmatrix}y&0&x\\z&y+z&0\\0&0&0\end{psmallmatrix}$
& $[3,q^2+q-2,0]$
& $n_5=3,\ n_7=3(q-1),\ n_{11}=(q-1)^2$\\[2mm] $\Pi_{7,3}$ & $\begin{psmallmatrix}y&z&x\\vz&y&0\\0&0&0\end{psmallmatrix}$
& $[1,q^2+q,0]$
& $n_7=q+1,\ n_{10}=1,\ n_{11}=q^2-1$\\[2mm] $\Pi_{7,4}$ & $\begin{psmallmatrix}y&z&x\\0&y&z\\0&0&0\end{psmallmatrix}$
& $[1,q^2+q,0]$
& $n_6=1,\ n_7=q,\ n_{11}=q^2$\\
\bottomrule
\end{tabular}
\caption{The four $o_7$-orbits with non-full support satisfying
\eqref{eq:o7-no-o4}. Here $v\in\F_q^*$ is a fixed nonsquare. }
\label{tab:o7-degenerate}
\end{table}

\begin{proposition}\label{prop:o7-degenerate}
Under assumption~\eqref{eq:o7-no-o4}, the planes contained in the span of a
sub-Segre variety of type $\mathcal S_{1,2}$ or $\mathcal S_{2,1}$ form exactly
four $G$-orbits, represented by Table~\ref{tab:o7-degenerate}.
\end{proposition}
\begin{proof}
By the above, 
a plane through $\ell_7$ with
non-full support has the same support variety $\mathcal S_{1,2}$ as $\ell_7$.
By \cite[Theorem 3.2 and Table 3]{LavrauwSheekey2017}, the possible intersections of a plane with $\Sg$ are the following: a plane, two  lines, a  line together with a point, a line, a conic, two points, three points, a single point in two distinct cases, or the empty set.
The planes containing a line in $o_4$ are
excluded by \eqref{eq:o7-no-o4}. The empty case does not allow a line of type $o_7$.
The conic case has support variety of type $\mathcal{S}_{1,1}$ and hence does not allow a line of type $o_7$ either.
The remaining four correspond to the tensors $o_{13},o_{14},o_{15},o_{16}$ from \cite{LavrauwSheekey2017}.
They correspond, in this order, to {$\Pi_{7,1},\Pi_{7,2},\Pi_{7,3},\Pi_{7,4}$}.

\pagebreak
We describe their geometry and verify all entries of the table.

The rank-one loci of
$\Pi_{7,1}$ and $\Pi_{7,2}$ are, respectively, two points and three noncollinear points.
The planes $\Pi_{7,3}$ and $\Pi_{7,4}$ have a unique rank-one point $P=[1:0:0]$. For $\Pi_{7,3}$ there
is a unique line with $2\times2$ support, namely $x=0$, external to its
support quadric and hence of type $o_{10}$. For $\Pi_{7,4}$ the unique line
with $2\times2$ support is $y=0$, tangent to its quadric and hence of
type $o_6$.
These geometric properties distinguish the four orbits. 

We now determine the RD and LOD for these four orbits, which will be used below.
Let $\ell=\PG(\langle A,B\rangle)$ be a line contained in one of these four planes.
Its points have matrix representation $M_\ell(x,y)=xA+yB$.
Since $\Pi_{7,1},\Pi_{7,2},\Pi_{7,3},$ and $\Pi_{7,4}$ contain no line of type $o_4$, the second
support of $\ell$ has vector dimension at least two.
It has dimension two precisely when there is a nonzero vector
$w\in\F_q^3$ such that $M_\ell(x,y)w=0$ for every $(x,y)$,
or equivalently $Aw=Bw=0$.
For the four plane orbits, solving $M_\pi(x,y,z)h=0$ with
$h=(h_1,h_2,h_3)^{\mathsf T}$ gives all such lines:
\[
\begin{array}{c|c|c}
 &\text{lines with }2\times2\text{ support}&\text{type}\\\hline
\Pi_{7,1}&y=0,\ x=0&o_5,\ o_6\\
\Pi_{7,2}&x=0,\ y=0,\ y+z=0&o_5,\ o_5,\ o_5\\
\Pi_{7,3}&x=0&o_{10}\\
\Pi_{7,4}&y=0&o_6
\end{array}
\]
For example, for $\Pi_{7,3}$ the two equations are
$yh_1+zh_2+xh_3=0$ and $vzh_1+yh_2=0$. For their common solution
set in the parameter plane to contain a line, the two linear forms must be
dependent. If $h_3=0$, dependence would force $h_2^2=vh_1^2$,
impossible for a nonzero $(h_1,h_2)$. If $h_3\ne0$, the second form
must vanish identically, giving $h_1=h_2=0$ and the line $x=0$.
The other three rows follow in a similar way.

The rank-one points are
\[
\begin{array}{c|l}
\Pi_{7,1}&[1:0:0],\ [0:0:1]\\
\Pi_{7,2}&[1:0:0],\ [0:0:1],\ [0:1:-1]\\
\Pi_{7,3},\Pi_{7,4}&[1:0:0].
\end{array}
\]
A line through exactly one such point has type $o_6$ or $o_7$ according
to its support, and a line through none has type $o_{10}$ or $o_{11}$.
For $\Pi_{7,1}$ the joining line of the two points has type $o_5$; among the
other $2q$ lines through those points exactly one has type $o_6$.
For $\Pi_{7,2}$ the three joining lines have type $o_5$; there are $3(q-1)$ lines through just one of the three points and $(q-1)^2$
through none. For $\Pi_{7,3}$ all $q+1$ lines through $P$ have type $o_7$,
and among the $q^2$ avoiding $P$ just $x=0$ has type $o_{10}$.
For $\Pi_{7,4}$ one of the $q+1$ lines through $P$ has type $o_6$, and all
$q^2$ lines avoiding $P$ have type $o_{11}$. This proves the RD and the  LOD as listed
in Table~\ref{tab:o7-degenerate}.

The different rank distributions imply that all the planes are inequivalent, except possibly $\Pi_{7,3}$ and $\Pi_{7,4}$. The presence of an $o_{10}$-line, as mentioned above, distinguishes $\Pi_{7,3}$ from $\Pi_{7,4}$. The statement follows.
\end{proof}

\subsection{The orbits with full support}

We now assume that $\pi$ is not contained in the span of any subvariety
isomorphic to $\mathcal S_{1,2}$ or $\mathcal S_{2,1}$, i.e. $\pi$ has full support. 

\subsubsection{The geometry determined by $\ell_7$}
To analyse the remaining
plane orbits, we first describe the geometry determined by the line $\ell_7$, using the representative in \eqref{eq:three-nonsym-lines}. 

Let $P=[e_1\otimes e_3]$
be the unique rank-one point of $\ell_7$, and put $\ell^{(1)}=\langle p_1,p_2\rangle$.
For $\alpha\in\F_q$ write $R_\alpha=[e_1\otimes(e_1+\alpha e_3)+e_2\otimes e_2]$.
Then $\ell_7=\{P\}\cup\{R_\alpha:\alpha\in\F_q\}$.
The support quadrics of its rank-two points are
\[
Q_\alpha=Q(R_\alpha)=\Seg(\ell^{(1)}\times \ell_{R_\alpha}^{(2)}),
\qquad
\ell_{R_\alpha}^{(2)}=\langle p_2,[e_1+\alpha e_3]\rangle.
\] In particular, $\ell^{(1)}=\ell_{R_\alpha}^{(1)}$  for each $\alpha.$
Their common intersection is the line of type $o_4$
\[
m=\bigcap_{\alpha\in\F_q}Q_\alpha=\Seg(\ell^{(1)}\times p_2)\in o_4.
\]
Every element of $G_{\ell_7}$ fixes $P$ and stabilises $m$. Moreover, $m$ is contained in the support variety $\mathcal S_{1,2}$, hence $\ell_7\cup m\subset\langle\Seg(\ell^{(1)}\times\PG(W))\rangle$.

Let $\rho_\alpha$ denote the polarity induced by $Q_\alpha$ on its solid and
set $\Pi_\alpha=R_\alpha^{\rho_\alpha}$. Define
\[
\Sigma_{\ell_7}=\langle P,\Pi_\alpha:\alpha\in\F_q\rangle.
\]
Then $\Sigma_{\ell_7}$ is a $4$-dimensional subspace of $\PG(8,q)$ represented by the matrix
\begin{equation}\label{eq:sigma-l7}
\Sigma_{\ell_7}:
\begin{pmatrix}
a&b&c\\ d&-a&e\\0&0&0
\end{pmatrix}
.
\end{equation}
Since an element of $G_{\ell_7}$ permutes the points $R_\alpha$, the quadrics $Q_\alpha$, and their polar planes $\Pi_\alpha$, $G_{\ell_7}$ stabilises $\Sigma_{\ell_7}$.

\begin{theorem}\label{thm:stab-l7}
Let $G_{P,m}^+=\PGL(V)_{p_1,\ell^{(1)}}\times\PGL(W)_{p_2,p_3}$.
Then $G_{\ell_7}$ is the stabiliser of $\Sigma_{\ell_7}$ in $G_{P,m}^+$.
In particular, $|G_{\ell_7}|=q^4(q-1)^3$, and $G_{\ell_7}$ acts transitively on its rank-two points.
\end{theorem}

\begin{proof}
By the above, $G_{\ell_7}\leq G_{P,m}^+$ and $G_{\ell_7}$ stabilises $\Sigma_{\ell_7}$.

Conversely, let $g\in(G_{P,m}^+)_{\Sigma_{\ell_7}}$. Since $g$ fixes $p_2$ and $p_3$ in the second factor, it permutes the lines $\ell_{R_\alpha}^{(2)}$ and hence the quadrics $Q_\alpha$.
Moreover,
\[
\Pi_\alpha=\Sigma_{\ell_7}\cap\langle Q_\alpha\rangle.
\]
Thus $g(Q_\alpha)=Q_\beta$ implies $g(\Pi_\alpha)=\Pi_\beta$.
Since $g$ maps poles to poles with respect to the
image quadrics, and $R_\alpha$ is the pole of $\Pi_\alpha$
with respect to $Q_\alpha$, we obtain $g(R_\alpha)=R_\beta$.
Hence $g$ permutes the rank-two points of $\ell_7$ and
fixes $P$, so $g\in G_{\ell_7}$.
\\
The elements of
$G_{\ell_7}$ are the projectivities induced by matrix pairs $(A,B)$ where
\begin{equation}\label{eq:stab-l7-matrices}
A=\begin{pmatrix}\lambda&\eta&\xi\\0&\mu&\zeta\\0&0&1\end{pmatrix},\qquad
B=\begin{pmatrix}\mu\nu/\lambda&0&0\\-\eta\nu/\lambda&\nu&0\\\theta&0&1\end{pmatrix},
\end{equation}
for $\lambda,\mu,\nu\in\F_q^*$ and $\eta,\xi,\zeta,\theta\in\F_q$.
Indeed,
$AM_{\ell_7}(x,y)B^{\mathsf T}
=M_{\ell_7}(\lambda(x+\theta y),\mu\nu y)$. The statement follows.
\end{proof}

\begin{remark}
It follows from the proof that the action of $G_{\ell_7}$ on the rank-two
points $R_\alpha$ is given by
\begin{equation}\label{eq:l7-affine-action}
\alpha\longmapsto\frac{\lambda}{\mu\nu}(\alpha+\theta),
\end{equation} which induces the full affine action of $\operatorname{AGL}(1,q)$.
\end{remark}

\subsubsection{Planes with a rank-two point outside $\ell_7$} We continue with the notation used in the previous subsection.
Suppose that $\pi=\langle\ell_7,R\rangle$ has full support and that
$R$ has rank two. Then $\ell_R^{(1)}\ne\ell^{(1)}$. Put
$s=\ell_R^{(1)}\cap \ell^{(1)}.$ We first explain the configurations and
notation used in  Proposition \ref{prop:l7-ranktwo-action}.

The relation between the two factors of $G_{\ell_7}$ can already be seen
geometrically in $\Sigma_{\ell_7}$.
For $p=[\beta e_1+e_2]\in\ell^{(1)}\setminus\{p_1\}$, the polar conics
corresponding to the points $R_\alpha$ pair $p$ with
$\varphi_{R_\alpha}(p)=[e_1-\beta e_2+\alpha e_3]$, see Lemma \ref{lem:polar-projectivity}.
Therefore, each element of $G_{\ell_7}$ preserves the following
bijection between the points of
$\ell^{(1)}\setminus\{p_1\}$ in the first factor and the lines
through $p_3$ distinct from $\langle p_2,p_3\rangle$
in the second factor: \begin{equation}\label{eq:linking-correspondence}
[\beta e_1+e_2]\longleftrightarrow
\langle[e_1-\beta e_2],p_3\rangle,
\qquad p_1\longleftrightarrow\langle p_2,p_3\rangle.
\end{equation} Specifically, an element of $G_{\ell_7}$ acting on the first factor by mapping the point $[\beta_1 e_1+e_2]$ to $[\beta_2 e_1+e_2]$ maps the line $\langle [e_1-\beta_1e_2],p_3\rangle$ to $\langle [e_1-\beta_2e_2],p_3\rangle$ in the second factor.

By Theorem \ref{thm:stab-l7}, there are two $G_{\ell_7}$-orbits of first support lines represented by:
$\ell_R^{(1)}=\langle p_2,p_3\rangle$ in case (a), and
$\ell_R^{(1)}=\langle p_1,p_3\rangle$ in case (b).
For each of these choices the following array lists representatives
for the second support line $\ell_R^{(2)}$:
\[
\begin{array}{c|ccccc}
&\mathrm i&\mathrm{ii}&\mathrm{iii}&\mathrm{iv}&\mathrm v\\\hline
(a)&\langle p_1,p_2+p_3\rangle&\langle p_1,p_2\rangle&
\langle p_1,p_3\rangle&\langle p_2,p_3\rangle&\langle p_1+p_2,p_3\rangle\\
(b)&\langle p_1,p_2+p_3\rangle&\langle p_1,p_2\rangle&
\langle p_1,p_3\rangle&\langle p_2,p_3\rangle&--.
\end{array}
\]
Fix one such $Q(R)=\Seg(\ell_R^{(1)}\times\ell_R^{(2)})$ and let $H$ be its stabiliser in $G_{\ell_7}$.
Then $H$ fixes $s=\ell_R^{(1)}\cap \ell^{(1)}$ in the first factor. The following array gives the fixed
points of its induced action on the second support, and one representative
$t$ of each point orbit on that line. The order of the representatives
specifies the subcases .1, .2, .3 of Table~\ref{tab:o7-22}.
\[
\begin{array}{c|c|c|c}
\text{case}&\text{fixed points on }\ell_R^{(2)}&
\text{representative } t=\varphi_R(s)&\text{number of orbits on } \ell_R^{(2)} \\\hline
(a)(i)&p_1,\ p_2+p_3&p_2+p_3,\ p_1,\ p_1+p_2+p_3&3\\
(a)(ii)&p_1,\ p_2&p_2,\ p_1,\ p_1+p_2&3\\
(a)(iii)&p_3&p_3,\ p_1&2\\
(a)(iv)&p_2,\ p_3&p_2,\ p_3,\ p_2+p_3&3\\
(a)(v)&p_3&p_3,\ p_1+p_2&2\\
(b)(i)&p_2+p_3&p_2+p_3,\ p_1&2\\
(b)(ii)&p_2&p_2,\ p_1&2\\
(b)(iii)&p_3&p_3,\ p_1&2\\
(b)(iv)&p_2,\ p_3&p_2,\ p_3,\ p_2+p_3&3
\end{array}.
\]
The corresponding condition on $R$ is $\varphi_R(s)=t$, or equivalently
$R\in T_{s,t}(R)$. If $t$ is fixed by $H$, this tangent plane is
preserved by $H$. The other point orbit is the complement of the listed
fixed points. It corresponds to rank-two points outside all these fixed
tangent planes. The following proposition proves that these conditions
are necessary and sufficient.

\begin{proposition}\label{prop:l7-ranktwo-action}
 %The rank-two points $R$, for which $\langle\ell_7,R\rangle$ has full support, determine twenty-two $G_{\ell_7}$-orbits of planes $\langle\ell_7,R\rangle$, represented in Table~\ref{tab:o7-22}.
 The rank-two points $R$ for which $\langle\ell_7,R\rangle$
has full support form twenty-two $G_{\ell_7}$-orbits.
The planes obtained from representatives of these point orbits
are listed in Table~\ref{tab:o7-22}.
\end{proposition}
\begin{proof}
The map $R\mapsto Q(R)=\Seg(\ell_R^{(1)}\times\ell_R^{(2)})$ is $G_{\ell_7}$-equivariant, meaning that $g(Q(R))=Q(g(R))$ for every $g\in G_{\ell_7}$. Consequently, rank-two points with inequivalent pairs of support lines $(\ell_R^{(1)},\ell_R^{(2)})$ lie in distinct $G_{\ell_7}$-orbits.
{The orbits are therefore distinguished by the nine
support pairs $(\ell_R^{(1)},\ell_R^{(2)})$ and the choices of $\varphi_R(s)$ above.
In Table~\ref{tab:o7-22}, the displayed matrix represents $\langle\ell_7,R\rangle$, and the coefficient of $z$ in that matrix represents $R$ in
each case.}

\emph{1. The first support line.}
By Theorem \ref{thm:stab-l7}, the group $G_{\ell_7}$ acts on the first factor as the full stabiliser of the flag
$(p_1,\ell^{(1)})$. Its orbits on lines different from $\ell^{(1)}$ are the lines
avoiding $p_1$ and the lines through $p_1$, giving cases (a) and (b).
Consider the subgroup
$\mathcal K=
\{(k,1):k\in\PGL(V),\ k|_{\ell^{(1)}}=\operatorname{id}_{\ell^{(1)}}\}.$
Every element of $\mathcal K$ fixes
$\Seg(\ell^{(1)} \times \PG( W))$ pointwise.
Hence $\mathcal K\le G_{\ell_7}$,
and its elements act trivially on the entire second factor.
Also, if $s=\ell^{(1)}\cap\ell_R^{(1)}$, then the subgroup \(\mathcal K_{\ell_R^{(1)}}\le G_{\ell_7,Q(R)}\)  induces the full point stabiliser $\PGL(\ell_R^{(1)})_s$ on $\ell_R^{(1)}$. To see this geometrically, choose $r\in \ell_R^{(1)}\setminus\{s\}$. The elations with axis $\ell^{(1)}$ and centre $s$ preserve $\ell_R^{(1)}$ and act as all translations on $\ell_R^{(1)}\setminus\{s\}$. The homologies with axis $\ell^{(1)}$ and centre $r$ also preserve $\ell_R^{(1)}$; they fix $r$ and act transitively on $\ell_R^{(1)}\setminus\{s,r\}$. Also,  $\mathcal K$ is transitive in the first factor on the lines
through $s$ different from $\ell^{(1)}$.
These observations will allow us to adjust the first factor while leaving the second factor
unchanged.

\emph{2. The nine support configurations.}
By the discussion in the preceding point, we may assume, without loss of generality, that
\[
\begin{array}{ll}
\textup{(a)}&
\ell_R^{(1)}=\langle p_2,p_3\rangle,\quad s=p_2,\\
\textup{(b)}&
\ell_R^{(1)}=\langle p_1,p_3\rangle,\quad s=p_1.
\end{array}
\]
We now determine the second-factor image of $G_{\ell_7}$ after fixing $\ell_R^{(1)}$ in the first factor.
Put $k=\langle p_1,p_3\rangle$ and $l=\langle p_2,p_3\rangle$
in the second factor.
The second-factor projection of $G_{\ell_7}$ is the two-point stabiliser
$J:=\PGL(W)_{p_2,p_3}$; this follows directly from Theorem \ref{thm:stab-l7}.
Also, let $k_s$ be the line corresponding to $s$ under 
\eqref{eq:linking-correspondence}.
Thus $k_s = k$ in case (a), and $k_s = l$ in case
(b). Since $s=\ell^{(1)}\cap\ell_R^{(1)}$ is fixed,
the second-factor image of the stabiliser of $\ell_R^{(1)}$
in $G_{\ell_7}$ is contained in $J_{k_s}$.
We show that this image is the whole group $J_{k_s}$. 
One inclusion follows from the preceding discussion. 
Conversely, let $j\in J_{k_s}$ and lift it to
$g\in G_{\ell_7}$. Its first component fixes $s$, so $g$ maps $\ell_R^{(1)}$
to a line $n$ through $s$, different from $\ell^{(1)}$.
By the transitivity of $\mathcal K$ established above, there
is an element of $\mathcal K$ mapping $n$ back to $\ell_R^{(1)}$.
Composing with this element yields a lift of $j$ in the stabiliser of $\ell_R^{(1)}$ within $G_{\ell_7}$, without changing its second component. Thus the second-factor image is $J_k$ in case~(a)
and $J$ in case~(b), since every element of $J$ preserves $l$.
In case \textup{(a)}, the group $J_k$ fixes $p_2$, $p_3$, $k$
and $l$. Its five orbits on lines have representatives
\[
\begin{array}{c|l}
\text{case}&\ell_R^{(2)}\\ \hline
\mathrm{(i)}&\langle p_1,p_2+p_3\rangle\\
\mathrm{(ii)}&\langle p_1,p_2\rangle\\
\mathrm{(iii)}&k\\
\mathrm{(iv)}&l\\
\mathrm{(v)}&\langle p_1+p_2,p_3\rangle.
\end{array}
\]
A line not through $p_3$ either contains $p_2$ or avoids it.
Elations with centre $p_3$ and axis $l$ act transitively
on $k\setminus\{p_3\}$.
We may therefore assume that the line meets $k$ at $p_1$.
If it contains $p_2$, this gives (ii).
Otherwise, its intersection with $l$ belongs to
$l\setminus\{p_2,p_3\}$.
The homologies with centre $p_2$ and axis $k$ fix $p_1$
and act transitively on $l\setminus\{p_2,p_3\}$, giving (i).
Among the lines through $p_3$, the lines $k$ and $l$
are fixed, giving (iii) and (iv).
The same homologies act transitively on the other lines
through $p_3$, giving (v).

In case~(b), the group $J$ fixes $p_2$ and $p_3$ individually.
It therefore distinguishes lines containing neither point,
only $p_2$, only $p_3$, or both.
The preceding transformations give transitivity in the first
two classes. Elations with centre $p_2$ and axis $l$
act transitively on the lines through $p_3$ other than $l$.
The last class consists of $l$ alone.
These are the four cases (i)--(iv).

\emph{3. The action on the second support line.}
We now fix both support lines $\ell_R^{(1)},\ell_R^{(2)}$ and put $H:=G_{\ell_7,Q(R)}.$ By the preceding discussion, $H$ acts on the second factor as $J_{k_s,\ell_R^{(2)}}$. We determine its action on  $\ell_R^{(2)}$
in terms of perspectivities. \\
In cases $(a)(i)$ and $(a)(ii)$, the two points
$\ell_R^{(2)}\cap k=p_1$ and $\ell_R^{(2)}\cap l$ are  fixed.
The homologies with centre $p_1$ and axis $l$ belong to $J_{k,\ell_R^{(2)}}$ and induce the full two-point stabiliser on $\ell_R^{(2)}$.
Thus there are three point orbits: the two fixed points and their complement.
In cases $(a)(iii)$ and $(a)(v)$, the elations with centre $p_3$ and axis $l$ induce all translations on $\ell_R^{(2)}\setminus\{p_3\}$. Together with the homologies with centre $p_3$ and axis $\langle p_1,p_2\rangle$, they  generate the full point stabiliser $\PGL(\ell_R^{(2)})_{p_3}$, whose point orbits are $\{p_3\}$ and its complement.
In case $(a)(iv)$, $\ell_R^{(2)}=l$: the points $p_2$ and $p_3$ are fixed, and the homologies with centre $p_2$ and axis $k$ act transitively on their complement.

For cases $(b)(i)$--$(b)(iii)$, let $t=\ell_R^{(2)}\cap l$.
Choose $r\in \ell_R^{(2)}\setminus \{t\}$.
The elations with centre $t$ and axis $l$, together with
the homologies with centre $r$ and axis $l$, fix $(p_2,p_3)$
and preserve $\ell_R^{(2)}$. On $\ell_R^{(2)}$ they induce the full point stabiliser.
Thus there are two point orbits, $\{t\}$ and its complement.
The fixed point $t$ is, respectively,
$p_2+p_3$, $p_2$ and $p_3$.
In (b)(iv) the same homologies as in (a)(iv) induce transitivity on
$l\setminus\{p_2,p_3\}$ and generate a group which has three point orbits on $l$.\\
In particular, whenever the induced group fixes a single
point, it is $2$-transitive on its complement. Whenever it fixes two points individually, it is transitive
on their complement.

\emph{4. From tangent planes to rank-two point orbits.}

Fix one of the support pairs above. Choose a rank-two point $R_0$
with these support lines, and put $Q=Q(R_0)$ and
$H=G_{\ell_7,Q}$.
Let $s=\ell^{(1)}\cap\ell_{R_0}^{(1)}$ and
$g_s=\Seg(s\times\ell_{R_0}^{(2)})$.
The tangent planes to $Q$ containing $g_s$ are precisely
$\Pi_t=T_{s,t}(R_0)$, for $t\in\ell_{R_0}^{(2)}$.
By Lemma~\ref{lem:polar-projectivity}, every rank-two point
$R\in\langle Q\rangle\setminus Q$ belongs to exactly one of these planes:
\[
R\in\Pi_t
\quad\Longleftrightarrow\quad
\varphi_R(s)=t.
\]
In particular, $\langle g_s,R\rangle=\Pi_{\varphi_R(s)}$.

We show that the $H$-orbits on these rank-two points correspond
exactly to the point orbits of $J_{k_s,\ell_{R_0}^{(2)}}$
on $\ell_{R_0}^{(2)}$.

If $h\in H$ induces $(h_1,h_2)$ on the two support lines,
then $h_1(s)=s$. Lemma~\ref{lem:polar-projectivity} gives
\[
\varphi_{h(R)}(s)
=(h_2\varphi_Rh_1^{-1})(s)
=h_2(\varphi_R(s)).
\]
Thus, if $\varphi_R(s)$ and $\varphi_{R'}(s)$ belong to different
orbits of $J_{k_s,\ell_{R_0}^{(2)}}$, then $R$ and $R'$
cannot be $H$-equivalent.

Conversely, suppose first that
$\varphi_R(s)=\varphi_{R'}(s)=t$.
The projectivity $\eta=\varphi_{R'}^{-1}\varphi_R$
fixes $s$. By the first part of the proof,
$\mathcal K_{\ell_{R_0}^{(1)}}$ induces the full stabiliser
of $s$ on $\ell_{R_0}^{(1)}$.
Hence there is an element
$\sigma\in\mathcal K_{\ell_{R_0}^{(1)}}$
inducing $\eta$ on the first support line.
Its second component is the identity, so
\[
\varphi_{\sigma(R)}
=\varphi_R\eta^{-1}
=\varphi_{R'}.
\]
The bijection in Lemma~\ref{lem:polar-projectivity}
therefore gives $\sigma(R)=R'$.
Thus $\mathcal K_{\ell_{R_0}^{(1)}}$ acts transitively
on the rank-two points of each fixed tangent plane $\Pi_t$.

Now suppose that $\varphi_R(s)$ and $\varphi_{R'}(s)$
belong to the same orbit of $J_{k_s,\ell_{R_0}^{(2)}}$.
By the second-factor image of $H$ established above,
there is an element $h\in H$ whose second component maps
$\varphi_R(s)$ to $\varphi_{R'}(s)$.
Then $h(R)$ and $R'$ both belong to
$\Pi_{\varphi_{R'}(s)}$.
The preceding argument gives an element of
$\mathcal K_{\ell_{R_0}^{(1)}}$ mapping $h(R)$ to $R'$.
This proves the claim.

There are $3+3+2+3+2=13$ cases in (a)
and $2+2+2+3=9$ cases in (b).
For each coefficient matrix of $z$ in Table~\ref{tab:o7-22},
write it as {$M_\pi(0,0,1)=uw_1^{\mathsf T}+e_3w_2^{\mathsf T}$},
where $u=e_2$ in case~(a) and $u=e_1$ in case~(b),
so that $[u]=s$.
The points $[w_1],[w_2]$ span the second support line,
and $[w_2]$ is the point $t$.
The represented rank-two point belongs to the tangent plane
at $\Seg(s,t)$, since its matrix is the sum of a matrix
in $u\otimes W$ and a matrix in $V\otimes w_2$.
By \eqref{eq:tangent-projectivity}, it therefore satisfies
$\varphi_R(s)=t$.
This verifies the representatives for all twenty-two cases.
\end{proof}

\pagestyle{plain}
\small
\renewcommand{\arraystretch}{1.15}
\footnotesize
\begin{longtable}{c c c c}
\caption{The twenty-two representatives arising from a rank-two point
$R\in\pi\setminus\ell_7$.
}\label{tab:o7-22}\\
\toprule
case & $M_\pi(x,y,z)$ & $\RD(\pi)$ & $\det M_\pi=0$\\
\midrule
\endfirsthead
\toprule
case & $M_\pi(x,y,z)$ & $\RD(\pi)$ & $\det M_\pi=0$\\
\midrule
\endhead
$(a)(i).1$ & $\begin{psmallmatrix}y&0&x\\z&y&0\\0&z&z\end{psmallmatrix}$ & $[1,2q,q^2-q]$ & $z(xz+y^2)=0$\\
$(a)(i).2$ & $\begin{psmallmatrix}y&0&x\\0&y+z&z\\z&0&0\end{psmallmatrix}$ & $[1,3q-1,(q-1)^2]$ & $xz(y+z)=0$\\
$(a)(i).3$ & $\begin{psmallmatrix}y&0&x\\z&y&0\\z&z&z\end{psmallmatrix}$ & $[1,2q-1,q^2-q+1]$ & $z(xy-xz-y^2)=0$\\
$(a)(ii).1$ & $\begin{psmallmatrix}y&0&x\\z&y&0\\0&z&0\end{psmallmatrix}$ & $[1,2q,q^2-q]$ & $xz^2=0$\\
$(a)(ii).2$ & $\begin{psmallmatrix}y&0&x\\0&y+z&0\\z&0&0\end{psmallmatrix}$ & $[2,3q-2,(q-1)^2]$ & $xz(y+z)=0$\\
$(a)(ii).3$ & $\begin{psmallmatrix}y&0&x\\z&y&0\\z&z&0\end{psmallmatrix}$ & $[1,3q-1,(q-1)^2]$ & $xz(y-z)=0$\\
$(a)(iii).1$ & $\begin{psmallmatrix}y&0&x\\z&y&0\\0&0&z\end{psmallmatrix}$ & $[1,2q,q^2-q]$ & $y^2z=0$\\
$(a)(iii).2$ & $\begin{psmallmatrix}y&0&x\\0&y&z\\z&0&0\end{psmallmatrix}$ & $[1,3q-1,(q-1)^2]$ & $xyz=0$\\
$(a)(iv).1$ & $\begin{psmallmatrix}y&0&x\\0&y&z\\0&z&0\end{psmallmatrix}$ & $[1,2q,q^2-q]$ & $yz^2=0$\\
$(a)(iv).2$ & $\begin{psmallmatrix}y&0&x\\0&y+z&0\\0&0&z\end{psmallmatrix}$ & $[1,3q,q(q-2)]$ & $yz(y+z)=0$\\
$(a)(iv).3$ & $\begin{psmallmatrix}y&0&x\\0&y+z&0\\0&z&z\end{psmallmatrix}$ & $[1,3q,q(q-2)]$ & $yz(y+z)=0$\\
$(a)(v).1$ & $\begin{psmallmatrix}y&0&x\\z&y+z&0\\0&0&z\end{psmallmatrix}$ & $[1,3q,q(q-2)]$ & $yz(y+z)=0$\\
$(a)(v).2$ & $\begin{psmallmatrix}y&0&x\\0&y&z\\z&z&0\end{psmallmatrix}$ & $[1,3q-1,(q-1)^2]$ & $yz(x+z)=0$\\
$(b)(i).1$ & $\begin{psmallmatrix}y+z&0&x\\0&y&0\\0&z&z\end{psmallmatrix}$ & $[1,3q,q(q-2)]$ & $yz(y+z)=0$\\
$(b)(i).2$ & $\begin{psmallmatrix}y&z&x+z\\0&y&0\\z&0&0\end{psmallmatrix}$ & $[1,3q-1,(q-1)^2]$ & $yz(x+z)=0$\\
$(b)(ii).1$ & $\begin{psmallmatrix}y+z&0&x\\0&y&0\\0&z&0\end{psmallmatrix}$ & $[2,q^2+q-1,0]$ & $\det\equiv0$\\
$(b)(ii).2$ & $\begin{psmallmatrix}y&z&x\\0&y&0\\z&0&0\end{psmallmatrix}$ & $[1,3q-1,(q-1)^2]$ & $xyz=0$\\
$(b)(iii).1$ & $\begin{psmallmatrix}y+z&0&x\\0&y&0\\0&0&z\end{psmallmatrix}$ & $[1,3q,q(q-2)]$ & $yz(y+z)=0$\\
$(b)(iii).2$ & $\begin{psmallmatrix}y&0&x+z\\0&y&0\\z&0&0\end{psmallmatrix}$ & $[2,3q-2,(q-1)^2]$ & $yz(x+z)=0$\\
$(b)(iv).1$ & $\begin{psmallmatrix}y&0&x+z\\0&y&0\\0&z&0\end{psmallmatrix}$ & $[2,q^2+q-1,0]$ & $\det\equiv0$\\
$(b)(iv).2$ & $\begin{psmallmatrix}y&z&x\\0&y&0\\0&0&z\end{psmallmatrix}$ & $[1,2q,q^2-q]$ & $y^2z=0$\\
$(b)(iv).3$ & $\begin{psmallmatrix}y&z&x\\0&y&0\\0&z&z\end{psmallmatrix}$ & $[2,2q-1,q^2-q]$ & $y^2z=0$\\
\bottomrule
\end{longtable}
\normalsize
\renewcommand{\arraystretch}{1}

\pagestyle{headings}

{Table~\ref{tab:o7-22} classifies the orbits of points $R$ of rank two under the action of $G_{\ell_7}$}.
Different point orbits may give the same plane, or planes equivalent
under $G$. To determine these identifications, we first compare rank
distributions, then the projective types of the cubics $C_\pi$, and
finally selected entries from the line-orbit distribution.

Put $\nuplane(\pi)=[n_6(\pi),n_7(\pi),n_{11}(\pi),n_{12}(\pi)]$.
These entries suffice for the distinctions below. We do not assert that
$o_{10}$-lines are absent: for example, the line $x=0$ in $\Pi_{7,3}$ has type $o_{10}$.

\begin{lemma}[Lines and {partial line-orbit distributions}]\label{lem:selected-counts}
If $f_\pi\not\equiv0$, every line of type $o_5,o_6,o_7,\\o_{10},o_{11}$ or
$o_{12}$ in $\pi$ is a linear component of $C_\pi$.
{The last column of Table~\ref{tab:o7-12} gives the partial line-orbit distribution $\nuplane(\pi)=[n_6(\pi),n_7(\pi),n_{11}(\pi),n_{12}(\pi)]$ for twelve of the $G$-orbits representatives given in Table~\ref{tab:o7-22}.}
\end{lemma}
\begin{proof}
The first assertion follows immediately from Table~\ref{tab:lines}.
A component is counted once, regardless of its multiplicity.
Recall that in all the representatives, $z=0$ is the fixed line $\ell_7$.
We verify every other possible component below. 

\emph{Cases $(a)(i).1$ and $(a)(i).3$.}
The remaining factors of $f_\pi$ are $xz+y^2$ and $xy-xz-y^2$.
They both define nonsingular conics, so there are no other linear components. The only relevant
line is $z=0$, giving $\nuplane=[0,1,0,0]$ in each case.

\emph{Case $(a)(i).2$.}
The other components are $y+z=0$ and $x=0$.
Their matrices are $\smallmat{-z&0&x\\0&0&z\\z&0&0}$ and
$\smallmat{y&0&0\\0&y+z&z\\z&0&0}$.
For the first, the minors $z^2,xz$ vanish simultaneously only at
$z=0$; its support dimensions are $(3,2)$, the second support being
$\langle p_1,p_3\rangle$. It has type $o_7$.
For the second, the minors include $z^2$ and $y(y+z)$, so every point
has rank two. Its columns span $V$ and its rows span $W$; it is not
contained in the span of a proper sub-Segre variety. Thus it has type
$o_{12}$, and $\nuplane=[0,2,0,1]$.

\emph{Case $(a)(ii).1$.}
The only further component is $x=0$, with matrix
$\smallmat{y&0&0\\z&y&0\\0&z&0}$.
Its minors include $y^2,z^2$, so its rank is constantly two.
Its first support is the whole first factor and its second support
is $\langle p_1,p_2\rangle$. Its support variety is $\mathcal S_{2,1}$,
so it has type $o_{11}$ and $\nuplane=[0,1,1,0]$.

\emph{Case $(a)(ii).2$.}
On $x=0$ the matrix is $\smallmat{y&0&0\\0&y+z&0\\z&0&0}$.
The minors $y(y+z)$ and $z(y+z)$ show that its only rank-one point
is $y+z=0$. Its support is $(3,2)$ with second support
$\langle p_1,p_2\rangle$, hence it has type $o_7$.
On $y+z=0$ the matrix is $\smallmat{-z&0&x\\0&0&0\\z&0&0}$.
Both supports are $\langle p_1,p_3\rangle$, and the only nonzero
minor, up to sign, is $xz$. The line joins two points of its support
quadric and has type $o_5$. Therefore $\nuplane=[0,2,0,0]$.

\emph{Case $(a)(ii).3$.}
On $y-z=0$ the matrix is $\smallmat{z&0&x\\z&z&0\\z&z&0}$.
Its minors $z^2,xz$ give a unique rank-one point at $z=0$.
Its first support is $\langle p_1,p_2+p_3\rangle$ and its second
support is the whole factor, so the line has type $o_7$.
On $x=0$ the matrix is $\smallmat{y&0&0\\z&y&0\\z&z&0}$.
The minors $y^2,yz,z(z-y)$ have no common projective zero.
Its support is $(3,2)$ with second support $\langle p_1,p_2\rangle$,
so it has type $o_{11}$. Hence $\nuplane=[0,2,1,0]$.

\emph{Case $(a)(iii).1$.}
The further component $y=0$ has matrix
$\smallmat{0&0&x\\z&0&0\\0&0&z}$.
Its minors $z^2,xz$ give one rank-one point at $z=0$.
Its support is $(3,2)$, with second support $\langle p_1,p_3\rangle$,
so it has type $o_7$ and $\nuplane=[0,2,0,0]$.

\emph{Case $(a)(iv).2$.}
The matrices on $y=0$ and $y+z=0$ are
$\smallmat{0&0&x\\0&z&0\\0&0&z}$ and
$\smallmat{-z&0&x\\0&0&0\\0&0&z}$.
The former has minors $z^2,xz$ and support $(3,2)$, with second support
$\langle p_2,p_3\rangle$; it has type $o_7$.
The latter has only the nonzero minor $-z^2$. Its two supports are
$\langle p_1,p_3\rangle$, and it is tangent to its support quadric
at $z=0$, so it has type $o_6$. Hence $\nuplane=[1,2,0,0]$.

\emph{Case $(a)(iv).3$.}
On $y=0$ and $y+z=0$ the respective matrices are
$\smallmat{0&0&x\\0&z&0\\0&z&z}$ and
$\smallmat{-z&0&x\\0&0&0\\0&z&z}$.
Each has minors $z^2,xz$ up to sign and just one rank-one point,
$z=0$. Their supports are respectively $(3,2)$, with second support
$\langle p_2,p_3\rangle$, and $(2,3)$, with first support
$\langle p_1,p_3\rangle$. Both lines have type $o_7$.
Thus $\nuplane=[0,3,0,0]$.

\emph{Cases $(b)(iv).2$ and $(b)(iv).3$.}
The only further component is $y=0$. Its matrices are respectively
$\smallmat{0&z&x\\0&0&0\\0&0&z}$ and
$\smallmat{0&z&x\\0&0&0\\0&z&z}$.
Both have first support $\langle p_1,p_3\rangle$ and second support
$\langle p_2,p_3\rangle$. The first has nonzero minor $z^2$ and is
tangent to its support quadric, hence of type $o_6$.
The second has nonzero minor $z(z-x)$ and is a secant, hence of type
$o_5$. The respective tuples are $[1,1,0,0]$ and $[0,1,0,0]$.
This exhausts the cases with nonzero determinant.

\emph{Case $(b)(ii).1$.}
Here $M=\smallmat{y+z&0&x\\0&y&0\\0&z&0}$ and $f_\pi\equiv0$.
Its minors $xy,xz,y(y+z),z(y+z)$ give exactly two rank-one points,
$P=[1:0:0]$ and $Q=[0:1:-1]$.
A line through $P$ has equation $\alpha y+\beta z=0$.
Writing $(y,z)=(\beta t,-\alpha t)$, its first support is $\langle e_1,\beta e_2-\alpha e_3\rangle$, whereas its second support is $\langle e_2,e_3\rangle$ if $\alpha=\beta$, and $\langle e_1,e_2,e_3\rangle$ if $\alpha\ne\beta$.
Thus $PQ$, with equation $y+z=0$, has support $(2,2)$ and type $o_5$.
The other $q$ lines through $P$ have support $(2,3)$ and type $o_7$.

A line through $Q$ has equation $\lambda x+\mu(y+z)=0$.
Apart from $PQ$, it can be written $x=a(y+z)$. Its rows span
$\langle e_2,e_1+ae_3\rangle $, whereas its columns span $V$. These $q$ lines have
support $(3,2)$ and type $o_7$.
The lines avoiding both points are exactly $x=ay+bz$ with $a\ne b$.
Their rows span $\langle e_2,e_1+ae_3,e_1+be_3 \rangle $, hence all of $W$.
The first support is the whole space $V$. They therefore have full support,
and all their points have rank two. These $q(q-1)$ lines have type
$o_{12}$, giving $\nuplane=[0,2q,0,q(q-1)]$.
The statement follows.
\end{proof}

\begin{remark}[Rank distributions]\label{rem:pointcounts}
The rank distributions in Table~\ref{tab:o7-22} follow from
the geometry of $C_\pi$ and the line types determined in
Lemma~\ref{lem:selected-counts}.
Let $P$ be the unique rank-one point of $\ell_7$.
The number of rational points of $C_\pi$ is
$r_1(\pi)+r_2(\pi)$, and
$r_3(\pi)=q^2+q+1-r_1(\pi)-r_2(\pi)$.
We distinguish the following cases.

\emph{(i) A line and a nonsingular conic.}
This occurs in $(a)(i).1$ and $(a)(i).3$.
In both cases, the line is $\ell_7$, of type $o_7$.
There is no rank-one point outside $\ell_7$.
Indeed, if $Q$ were such a point, the line $\langle P,Q\rangle$
would be of type $o_5$, contrary to the nonsingularity
of the residual conic.
Hence $r_1(\pi)=1$.
In $(a)(i).1$, the line is tangent to the conic at $P$,
so their union has $2q+1$ rational points.
Thus $\RD(\pi)=[1,2q,q^2-q]$.
In $(a)(i).3$, the line meets the conic in two distinct
rational points, so their union has $2q$ rational points.
Thus $\RD(\pi)=[1,2q-1,q^2-q+1]$.

\emph{(ii) Three distinct nonconcurrent lines.}
Their union has $3q$ rational points.
In $(a)(i).2$, the component lines have types
$o_7,o_7,o_{12}$.
Hence $\RD(\pi)=[1,3q-1,(q-1)^2]$.
In $(a)(ii).2$, the component lines have types
$o_7,o_7,o_5$.
The $o_5$-line meets the two $o_7$-lines at its two
distinct rank-one points.
These are all the rank-one points in $\pi$,
giving $\RD(\pi)=[2,3q-2,(q-1)^2]$.
In $(a)(ii).3$, the component lines have types
$o_7,o_7,o_{11}$.
The two $o_7$-lines have the same rank-one point $P$,
whereas the $o_{11}$-line has constant rank two.
Thus $\RD(\pi)=[1,3q-1,(q-1)^2]$.

\emph{(iii) Three distinct concurrent lines.}
This occurs in $(a)(iv).2$ and $(a)(iv).3$.
Their union has $3q+1$ rational points.
In $(a)(iv).2$, the component lines have types
$o_7,o_7,o_6$; in $(a)(iv).3$, all three have type $o_7$.
In both cases, the three lines meet at $P$,
which is the unique rank-one point of each line.
Hence $\RD(\pi)=[1,3q,q(q-2)]$ in both cases.

\emph{(iv) A double line and a simple line.}
This occurs in $(a)(ii).1$, $(a)(iii).1$,
$(b)(iv).2$ and $(b)(iv).3$.
The union has $2q+1$ rational points.
In $(a)(ii).1$, the lines have types $o_7,o_{11}$,
so $P$ is the only rank-one point.
In $(a)(iii).1$, both lines have type $o_7$ and
their unique rank-one point is their intersection $P$.
In $(b)(iv).2$, the lines have types $o_7,o_6$,
again with common rank-one point $P$.
These three cases therefore have
$\RD(\pi)=[1,2q,q^2-q]$.
In $(b)(iv).3$, the lines have types $o_7,o_5$
and meet at $P$.
Hence $\RD(\pi)=[2,2q-1,q^2-q]$.

\emph{(v) The plane is contained in $\Sec$.}
In $(b)(ii).1$, the determinant is identically zero.
The proof of Lemma~\ref{lem:selected-counts} gives exactly
two rank-one points.
All other points have rank two, so
$\RD(\pi)=[2,q^2+q-1,0]$.

The remaining ten representatives have the same rank
distributions as their equivalent chosen representatives,
by the explicit transformations in
Appendix~\ref{app:equivalences}.
This gives every rank distribution in Table~\ref{tab:o7-22}.
\end{remark}

\begin{proposition}\label{prop:o7-12}
The twenty-two representatives in Table~\ref{tab:o7-22} form exactly twelve
$G$-orbits of planes. A set of representatives, together with the invariants
which separate them, is given in Table~\ref{tab:o7-12}.
\end{proposition}

\pagestyle{plain}
\small
\renewcommand{\arraystretch}{1.3}
\footnotesize
\begingroup
\setlength{\LTpre}{\dimexpr\LTpre-4.62pt\relax}
\begin{longtable}{>{\raggedright\arraybackslash}p{1.4cm} >{\raggedright\arraybackslash}p{3.5cm} >{\raggedright\arraybackslash}p{3.1cm} >{\raggedright\arraybackslash}p{2.8cm} >{\raggedright\arraybackslash}p{2.1cm}}
\caption{The twelve $G$-orbits arising from Table~\ref{tab:o7-22}. The final column lists $\nuplane=[n_6,n_7,n_{11},n_{12}]$; other line counts are omitted.}\label{tab:o7-12}\\
\toprule
chosen case & cases in the same $G$-orbit & $\RD$ & cubic type & $\nuplane$\\
\midrule
\endfirsthead
\toprule
chosen case & cases in the same $G$-orbit & $\RD$ & cubic type & $\nuplane$\\
\midrule
\endhead
$(a)(i).1$ & $(a)(i).1$ & $[1,2q,q^2-q]$ & line + nonsingular conic, tangent & $[0,1,0,0]$\\
$(a)(i).2$ & $(a)(i).2,\allowbreak(a)(iii).2,\allowbreak(a)(v).2$ & $[1,3q-1,\allowbreak(q-1)^2]$ & triangle & $[0,2,0,1]$\\
$(a)(i).3$ & $(a)(i).3$ & $[1,2q-1,q^2-q+1]$ & line + nonsingular conic, secant & $[0,1,0,0]$\\
$(a)(ii).1$ & $(a)(ii).1$ & $[1,2q,q^2-q]$ & simple line + double line & $[0,1,1,0]$\\
$(a)(ii).2$ & $(a)(ii).2,\allowbreak(b)(iii).2$ & $[2,3q-2,\allowbreak(q-1)^2]$ & triangle & $[0,2,0,0]$\\
$(a)(ii).3$ & $(a)(ii).3,\allowbreak(b)(i).2,\allowbreak(b)(ii).2$ & $[1,3q-1,\allowbreak(q-1)^2]$ & triangle & $[0,2,1,0]$\\
$(a)(iii).1$ & $(a)(iii).1,\allowbreak(a)(iv).1$ & $[1,2q,q^2-q]$ & simple line + double line & $[0,2,0,0]$\\
$(a)(iv).2$ & $(a)(iv).2,\allowbreak(b)(iii).1$ & $[1,3q,q(q-2)]$ & three concurrent lines & $[1,2,0,0]$\\
$(a)(iv).3$ & $(a)(iv).3,\allowbreak(a)(v).1,\allowbreak(b)(i).1$ & $[1,3q,q(q-2)]$ & three concurrent lines & $[0,3,0,0]$\\
$(b)(ii).1$ & $(b)(ii).1,\allowbreak(b)(iv).1$ & $[2,q^2+q-1,0]$ & $\det\equiv0$ & \shortstack[l]{$[0,2q,0, $\\$q(q-1)]$}\\
$(b)(iv).2$ & $(b)(iv).2$ & $[1,2q,q^2-q]$ & simple line + double line & $[1,1,0,0]$\\
$(b)(iv).3$ & $(b)(iv).3$ & $[2,2q-1,q^2-q]$ & simple line + double line & $[0,1,0,0]$\\
\bottomrule
\end{longtable}
\endgroup
\normalsize
\renewcommand{\arraystretch}{1}

\pagestyle{headings}

\begin{proof}
First separate planes with different rank distributions.
For distribution $[1,2q,q^2-q]$, the cubic $C_\pi$ in $(a)(i).1$ is a line
and a nonsingular conic, whereas the other three cubics consist of a
simple line and a double line. Among those three, $(a)(ii).1$ has
$n_{11}=1$, $(b)(iv).2$ has $n_6=1$, and $(a)(iii).1$ has both
counts zero. They are therefore inequivalent.
For distribution $[1,3q-1,(q-1)^2]$, both cubics are triangles;
$(a)(i).2$ has $n_{12}=1$, whereas $(a)(ii).3$ has $n_{11}=1$.
For distribution $[1,3q,q(q-2)]$, both cubics consist of three
concurrent lines; $(a)(iv).2$ has $n_6=1$ and $(a)(iv).3$ has $n_6=0$.
All other chosen rows have distinct rank distributions.

Finally the identities in Lemma~\ref{lem:o7-explicit-equivalences}
map each remaining representative to the chosen representative in its
row. They are explicit elements of $G$, with the changes of parameter
coordinates recorded in Appendix~\ref{app:equivalences}.
They establish all ten identifications in Table~\ref{tab:o7-12}.
The preceding distinctions prove that no two different rows are equivalent.
\end{proof}

\begin{remark}
\looseness=-1
The orbit represented by $(b)(ii).1$ has the same rank distribution as the
non-full support orbit $\Pi_{7,1}$, but the two are not equivalent. Their line distributions
also distinguish them:
\[
\begin{aligned}
\LOD(\Pi_{7,1})&:\quad n_5=1,\ n_6=1,\ n_7=2q-1,\ n_{11}=q(q-1),\\
\LOD((b)(ii).1)&:\quad n_5=1,\ n_7=2q,\ n_{12}=q(q-1).
\end{aligned}
\]
More generally, these twelve orbits have full support, so none is
equivalent to a plane in Table~\ref{tab:o7-degenerate}.
\end{remark}

\subsubsection{Planes with no rank-two point outside $\ell_7$}

It remains to consider planes satisfying \eqref{eq:o7-no-o4} for which
$\pi\setminus\ell_7$ contains no rank-two point. The next elementary observation
explains why the corresponding rank distribution is then forced.

\begin{lemma}\label{lem:o7-no-rank2-rd}
Assume that $\pi\supseteq\ell_7$ contains no line of type $o_4$ and no rank-two
point outside $\ell_7$. Then $\RD(\pi)=[1,q,q^2]$.
\end{lemma}

\begin{proof}
Let $P$ be the unique rank-one point of $\ell_7$. Suppose that there were a
second rank-one point $S\in\pi\setminus\ell_7$. 
Since $\pi$ does not contain a line of type $o_4$, the line $\langle P,S\rangle\neq \ell_7$ is a secant line to $\Sg$, contradicting the assumption that $\pi$ does not contain rank-two points outside $\ell_7$.

\end{proof}

{Next, we show that there is a single $G$-orbit of planes satisfying the assumptions in this subsection.}

\begin{proposition}\label{prop:o7-rd-1qq2}
There is a unique $G$-orbit of planes containing a line $\ell_7$ of type $o_7$, no line
of type $o_4$, and no rank-two point outside $\ell_7$.
Among planes containing an $o_7$-line, there is a unique $G$-orbit with rank distribution
$[1,q,q^2]$,
{represented by}
\begin{equation}\label{eq:o7-rd-1qq2-rep}
\pi_v:\qquad
M_{\pi_v}(x,y,z)=
\begin{pmatrix}
 y&z&x\\
 vz&y&0\\
 0&0&z
\end{pmatrix},
\end{equation}
where $v\in\F_q^*$ is any fixed nonsquare in $\fq.$
\end{proposition}

\begin{proof}
Let $\pi=\langle\ell_7,R\rangle$ have rank distribution $[1,q,q^2]$.
Adding a suitable matrix from the vector space corresponding to $\ell_7$ makes the $(1,3)$ and $(1,1)$ entries of $M_R$ zero, that is,
\[
M_R=
\begin{pmatrix}
0&a&0\\ b&c&d\\ e&f&g
\end{pmatrix},
\qquad -a(bg-de)\neq0.
\]
After rescaling assume $a=1$.
The cubic $C_\pi$  is defined by
\begin{align}
0=g y^2z +(cg-df)yz^2-(bg-de)z^3 
+x\bigl(bfz^2-eyz-cez^2\bigr). \label{eq:o7-cubic-general-v3}
\end{align}
Since the only points of rank at most
two are the points of $\ell_7$, the cubic has no $\F_q$-rational point with
$z\neq0$.

If $e\neq0$, set $z=1$ and choose $y$ so that $bf-ce-ey\neq0$; then
\eqref{eq:o7-cubic-general-v3} {has a solution} $x\in\F_q$, a contradiction.
Thus $e=0$. Now $bg\neq0$, and if $f\neq0$ the coefficient $bf$ of $x$ is
nonzero, giving the same contradiction. Hence $f=0$. It follows that
\[
C_\pi:\qquad gz\bigl(y^2+cyz-bz^2\bigr)=0,
\qquad bg\neq0.
\]
The residual binary quadratic has no non-trivial zero over $\fq$. Since $q$ is odd,
its discriminant $\Delta=c^2+4b$
is a nonsquare.

Fix a nonsquare $v\in\F_q^*$. Since $v$ and $\Delta$ are nonsquares, there exists $\mu\in\F_q^*$ such that $\mu^2=\frac{v\Delta}{4b^2}$.
Set $\beta=\frac{c}{2b},\quad \gamma=\frac{4bg}{\Delta}$,
and define
\[
A=
\begin{pmatrix}
1&\beta&-\dfrac{cd}{2bg}\\
0&\mu&-\dfrac{\mu d}{g}\\
0&0&1
\end{pmatrix},\qquad
B=
\begin{pmatrix}
\mu\gamma&0&0\\
-\beta\gamma&\gamma&0\\
0&0&1
\end{pmatrix}.
\]
These matrices have the form in \eqref{eq:stab-l7-matrices}, hence
$(A,B)\in G_{\ell_7}$. Moreover,
\[
AM_RB^{\mathsf T}
=\kappa(e_1 e_1^{\mathsf T}+e_2 e_2^{\mathsf T})
+g\begin{pmatrix}0&1&0\\v&0&0\\0&0&1\end{pmatrix},
\qquad
\kappa=\frac{2bcg\mu}{\Delta}.
\]
Since $e_1 e_1^{\mathsf T}+e_2 e_2^{\mathsf T}$ belongs to the vector space underlying $\ell_7$, this
maps $\pi$ to $\pi_v$. Its determinant is $z(y^2-vz^2)$,
so $\RD(\pi_v)=[1,q,q^2]$.
\end{proof}

Combining the three mutually exclusive parts gives the complete $o_7$
classification.

\begin{theorem}[Planes containing an $o_7$-line]\label{thm:o7-classification}
There are exactly seventeen $G$-orbits of planes which contain a line of type
$o_7$ and no line of type $o_4$: 
\begin{enumerate}[label=\textup{(\roman*)}]
\item four have support variety a proper subvariety of $\mathcal S_{2,2}$;
\item twelve contain a rank-two point outside $\ell_7$ and have support variety $\mathcal S_{2,2}$;
\item one has rank distribution $[1,q,q^2]$.
\end{enumerate}
Together with the four orbits already encountered in the $o_4$ analysis, the
planes containing a line of type $o_7$ form exactly twenty-one $G$-orbits.
\end{theorem}

\begin{proof}
The four orbits with non-full support are given by Proposition~\ref{prop:o7-degenerate};
the twelve full-support orbits obtained from rank-two points are given by
Proposition~\ref{prop:o7-12}; and Proposition~\ref{prop:o7-rd-1qq2} gives the
unique remaining orbit. These cases are mutually exclusive. Finally,
Lemma~\ref{lem:o4-o7-overlap} contributes the four $o_4$-orbits excluded by the
standing assumption \eqref{eq:o7-no-o4}.
\end{proof}

\section{Planes meeting $\Sg$ and containing a line in $o_{11}$}\label{sec:o11}
Consider the representative $\ell_{11}\in o_{11}$ defined by Equation \eqref{eq:three-nonsym-lines}. Every point of $\ell_{11}$ has rank two, with first support
$\ell^{(1)}=\langle p_1,p_2\rangle$. 
The line $\ell_{11}$ has matrix representation
\[
M_{\ell_{11}}(x,y)=
\begin{pmatrix}
x&y&0\\
0&x&y\\
0&0&0
\end{pmatrix}.
\]
Write $R_\alpha=[M_{\ell_{11}}(1,\alpha)]$ for $\alpha\in\F_q$ and $R_\infty=[M_{\ell_{11}}(0,1)]$. Then
$\ell_{11}=\{R_\alpha:\alpha\in\F_q\}\cup\{R_\infty\}$.
Their second support lines are
$\ell_{R_\alpha}^{(2)}=\langle[e_1+\alpha e_2],[e_2+\alpha e_3]\rangle$
and $\ell_{R_\infty}^{(2)}=\langle p_2,p_3\rangle$.
Their respective equations are $\alpha^2t_1-\alpha t_2+t_3=0$ and
$t_1=0$. These are precisely the tangents to the nonsingular conic
$\cC:t_2^2-4t_1t_3=0$, at
$c_\alpha=[1:2\alpha:\alpha^2]$ and $c_\infty=p_3$.

\begin{remark}\label{rem-o11 corr-psi}
  There is also a geometrically defined correspondence between $\ell^{(1)}$
and $\cC$. For each $R\in\ell_{11}$ let $c_R$ be the point of tangency
of $\ell_R^{(2)}$ with $\cC$. By Lemma~\ref{lem:polar-projectivity}
there is a unique $s_R\in\ell^{(1)}$ such that
$R\in T_{s_R,c_R}(R)$. Put $\psi(s_R)=c_R$.
For $R_\alpha$, the identity
\[
M_{\ell_{11}}(1,\alpha)
=e_1(e_1+2\alpha e_2+\alpha^2e_3)^{\mathsf T}
-(\alpha e_1-e_2)(e_2+\alpha e_3)^{\mathsf T}
\]
places this point in the tangent plane at
$\Seg([\alpha e_1-e_2],c_\alpha),$ hence $s_{R_\alpha}=[\alpha e_1-e_2].$
For $R_\infty$, the corresponding point is $s_{R_\infty}=p_1$.
Thus the bijection  $\psi:\ell^{(1)}\to\cC$ is defined as
$\psi([u_1:u_2:0])=[u_2^2:-2u_1u_2:u_1^2]$.
An element stabilising $\ell_{11}$ must preserve this correspondence,
since it preserves the support quadrics and their tangent planes.  
\end{remark}

\begin{proposition}\label{thm:stab-l11}
The stabiliser $G_{\ell_{11}}$ consists of the elements $g=(h_1,h_2)$ such
that $h_1$ preserves $\ell^{(1)}$, $h_2$ preserves $\cC$, and
\begin{equation}\label{eq:l11-link}
h_2\psi(s)=\psi(h_1s)\qquad(s\in\ell^{(1)}).
\end{equation}
It has matrix representatives
\[
A=\begin{pmatrix}a&b&r\\c&d&s\\0&0&1\end{pmatrix},\qquad
B=\begin{pmatrix}d^2&-cd&c^2\\-2bd&ad+bc&-2ac\\b^2&-ab&a^2\end{pmatrix},
\qquad ad-bc\ne0,
\]
where $r,s\in\F_q$. Its order is $q^2|\GL(2,q)|$, and its induced
action on $\ell_{11}$ is the full projective group of that line.
\end{proposition}
\begin{proof}
The support  $(2,3)$ of $\ell_{11}$ excludes interchange of the factors, hence $G_{\ell_{11}}\le G^+.$
The hyperbolic quadrics associated with the rank-two points of $\ell_{11}$ determine the line $\ell^{(1)}$ in the first factor and the tangents to $\mathcal C$ in the second factor. In particular, $G_{\ell_{11}}\leq \PGL(3,q)_{\ell^{(1)}}\times\PGL(3,q)_{\mathcal C}$.
The preceding tangent-plane construction described in Remark~\ref{rem-o11 corr-psi} proves \eqref{eq:l11-link} for every element of $G_{\ell_{11}}$.
Conversely, choose $A$ as displayed. Substitution in $\psi$ gives the
displayed $B$, with determinant $(ad-bc)^3$.
This is the unique projectivity satisfying \eqref{eq:l11-link}:
a nonsingular conic has at least four points, no three collinear,
and a projectivity is determined by its action on a projective frame.
Direct multiplication gives
$AM_{\ell_{11}}(x,y)B^{\mathsf T}
=(ad-bc)M_{\ell_{11}}(dx-cy,-bx+ay)$.
Thus each such pair stabilises $\ell_{11}$, proving the converse.
There are $|\GL(2,q)|$ choices for the upper-left block and $q^2$
choices for $r,s$. The statement follows.\end{proof}

{Every plane under consideration meets the Segre variety $\mathcal S_{2,2}$ in a point
$P=\Seg(s,t)$, necessarily outside $\ell_{11}$.
We determine the action of $G_{\ell_{11}}$ on the points of $\mathcal S_{2,2}$.}
For $t\in\PG(W)$, let $H_t$ be the subgroup of $G_{\ell_{11}}$ whose second component
fixes $t$. Then $H_t$ acts on the second factor as a point stabiliser inside the full stabiliser of the conic $\mathcal C$.

\begin{lemma}\label{lem:l11-points}
If $t\in\cC$, the first-factor orbits of $H_t$ are
$\{\psi^{-1}(t)\}$, $\ell^{(1)}\setminus\{\psi^{-1}(t)\}$, and
$\PG(V)\setminus\ell^{(1)}$.
If $t$ is exterior to $\cC$, let $c_1,c_2$ be its two points of tangency and put
$s_i=\psi^{-1}(c_i)$. The first-factor orbits are $\{s_1,s_2\}$,
$\ell^{(1)}\setminus\{s_1,s_2\}$, and $\PG(V)\setminus\ell^{(1)}$.
If $t$ is interior to $\cC$, the first-factor orbits are $\ell^{(1)}$ and $\PG(V)\setminus\ell^{(1)}$.
Consequently $G_{\ell_{11}}$ has eight orbits on the points of $\mathcal S_{2,2}$.
\end{lemma}
\begin{proof}

By Proposition~\ref{thm:stab-l11}, the action of $H_t$ on
$\ell^{(1)}$ is determined, through $\psi$, by the action
of the stabiliser of $t$ in the full stabiliser of $\mathcal C$.

Suppose first that $t\in\mathcal C$.
The correspondence $\psi$ identifies the stabiliser of $t$
on $\mathcal C$ with the full stabiliser of
$s=\psi^{-1}(t)$ on $\ell^{(1)}$.
Thus  $H_t$ acts on the first factor as the full stabiliser
of the flag $(s,\ell^{(1)})$.
Its orbits on $\ell^{(1)}$ are $\{s\}$ and
$\ell^{(1)}\setminus\{s\}$.

Suppose next that $t$ is exterior to $\mathcal C$.
Let $c_1,c_2$ be the points of contact of its two tangents,
and put $s_i=\psi^{-1}(c_i)$.
An element preserving $\mathcal C$ fixes $t$ if and only if
it preserves the pair $\{c_1,c_2\}$.
It follows from Proposition \ref{thm:stab-l11} that $H_t$ induces the full stabiliser
of $\{s_1,s_2\}$ on $\ell^{(1)}$.
Hence its two orbits on $\ell^{(1)}$ are the stated pair
and its complement.

Finally, suppose that $t$ is interior to $\mathcal C$.
In this case, the stabiliser of $t$ is transitive on $\mathcal C$.
Through $\psi$, this proves that $H_t$ is transitive on
$\ell^{(1)}$.

For every {choice of }$t$, Proposition~\ref{thm:stab-l11} also shows that
$H_t$ contains all elements whose second component is the
identity and whose first component fixes $\ell^{(1)}$
pointwise.
Their first components include all elations with axis
$\ell^{(1)}$, which act transitively on
$\PG(V)\setminus\ell^{(1)}$.
This gives one further orbit in each case. The statement follows.
\end{proof}

\begin{table}[ht]
\centering
\small
\begin{tabular}{c c c}
\toprule
& matrix representation & $\RD$\\
\midrule
$\Lambda_{11,1}$&$\begin{psmallmatrix}x&y&z\\0&x&y\\0&0&0\end{psmallmatrix}$&$[1,q^2+q,0]$\\[2mm]
$\Lambda_{11,2}$&$\begin{psmallmatrix}x&y&0\\0&x&y+z\\0&0&0\end{psmallmatrix}$&$[2,q^2+q-1,0]$\\[2mm]
$\Lambda_{11,3}$&$\begin{psmallmatrix}x&y&0\\0&x&y\\0&0&z\end{psmallmatrix}$&$[1,2q,q^2-q]$\\[2mm]
$\Lambda_{11,4}$&$\begin{psmallmatrix}x&y+z&0\\0&x+z&y\\0&0&0\end{psmallmatrix}$&$[3,q^2+q-2,0]$\\[2mm]
$\Lambda_{11,5}$&$\begin{psmallmatrix}x&y&0\\0&x&y\\0&z&0\end{psmallmatrix}$&$[1,3q-1,(q-1)^2]$\\[2mm]
$\Lambda_{11,6}$&$\begin{psmallmatrix}x+z&y&-vz\\0&x&y\\0&0&0\end{psmallmatrix}$&$[1,q^2+q,0]$\\[2mm]
$\Lambda_{11,7}$&$\begin{psmallmatrix}x&y&0\\0&x&y\\z&0&-vz\end{psmallmatrix}$&$[1,q+1,q^2-1]$\\
\bottomrule
\end{tabular}
\caption{The seven plane representatives meeting $\Sg$ and containing $\ell_{11}$; here $v$ is a fixed nonsquare.}
\label{tab:o11}
\end{table}

\begin{proposition}\label{prop:o11-seven}
The planes meeting $\Sg$ and containing a line of type $o_{11}$ form seven
$G$-orbits. They are represented in Table~\ref{tab:o11}. Their relation
with the $o_7$-line classification is as listed in the following  table.
\[
\begin{array}{c|ccccccc}
\text{row}&1&2&3&4&5&6&7\\
\text{orbit}&\Pi_{7,4}&\Pi_{7,1}&(a)(\mathrm{ii}).1&\Pi_{7,2}&(a)(\mathrm{ii}).3&\Pi_{7,3}&\text{new}\\
\text{an }o_7\text{-line}&y=0&y=0&x=0&x+z=0&x=0&x=0&\text{none}.
\end{array}
\]
\end{proposition}
\begin{proof}
For $t=p_3\in\cC$, take $s=p_1,p_2,p_3$ in Lemma~\ref{lem:l11-points}, corresponding to representatives of the orbits $\{\psi^{-1}(t)\}$, $\ell^{(1)}\setminus\{\psi^{-1}(t)\}$, and $\PG(V)\setminus\ell^{(1)}$, respectively. The planes $\langle\ell_{11},\Seg(s,t)\rangle$
are $\Lambda_{11,1},\Lambda_{11,2},\Lambda_{11,3}$, respectively.
For the exterior point $t=p_2$, take $s=p_1,p_1+p_2,p_3$.
The last two choices give $\Lambda_{11,4},\Lambda_{11,5}$.
The first gives $\Lambda_{11,2}$ again, because
$\langle e_1e_1^{\mathsf T}+e_2e_2^{\mathsf T},e_1e_2^{\mathsf T}+e_2e_3^{\mathsf T},e_1e_2^{\mathsf T}\rangle
=\langle e_1e_1^{\mathsf T}+e_2e_2^{\mathsf T},e_1e_2^{\mathsf T}+e_2e_3^{\mathsf T},e_2e_3^{\mathsf T}\rangle$.
For the interior point $t=[1:0:-v]$, the choices $s=p_1,p_3$ give
$\Lambda_{11,6},\Lambda_{11,7}$. Thus eight point orbits give at most seven
plane orbits.

We verify the indicated $o_7$-lines explicitly.
In $\Lambda_{11,1}$ and $\Lambda_{11,2}$, the equation $y=0$ gives respectively
$\smallmat{x&0&z\\0&x&0\\0&0&0}$ and
$\smallmat{x&0&0\\0&x&z\\0&0&0}$.
In both cases the minors $x^2,xz$ give exactly one rank-one point,
$x=0$, and the supports are $(2,3)$.
In $\Lambda_{11,3}$, the equation $x=0$ gives
$\smallmat{0&y&0\\0&0&y\\0&0&z}$; the minors $y^2,yz$ give the
unique rank-one point $y=0$, and its support is $(3,2)$.
In $\Lambda_{11,4}$, the equation $x+z=0$ gives
$\smallmat{x&y-x&0\\0&0&y\\0&0&0}$.
The minors $xy,y(y-x)$ vanish simultaneously exactly when $y=0$;
the support is $(2,3)$.
In $\Lambda_{11,5}$, the equation $x=0$ gives
$\smallmat{0&y&0\\0&0&y\\0&z&0}$.
Its minors $y^2,yz$ again give only $y=0$, and the support is $(3,2)$.
Finally, in $\Lambda_{11,6}$, the equation $x=0$ gives
$\smallmat{z&y&-vz\\0&0&y\\0&0&0}$.
Its minors $yz,y^2$ give only $y=0$, and its support is $(2,3)$.
Thus all six lines have rank distribution $[1,q,0]$ and support
variety $\mathcal S_{1,2}$ or $\mathcal S_{2,1}$, so have type $o_7$.

The six transformations in Appendix~\ref{app:equivalences} identify
these planes with $\Pi_{7,4}$, $\Pi_{7,1}$, $(a)(ii).1$, $\Pi_{7,2}$, $(a)(ii).3$ and
$\Pi_{7,3}$, respectively.
This also proves their rank distributions and selected line orbit counts $\nuplane=[n_6,n_7,n_{11},n_{12}],$
 and proves that the six orbits are distinct.

For $\Lambda_{11,7}$ the determinant is $z(y^2-vx^2)$.
Since $v$ is a nonsquare, the $\F_q$-rational points of $C_\pi$ are precisely the points on the line $\ell_{11}:z=0$, together with the rank-one point $[0:0:1]$. 
Any other line has $q$ points outside $z=0$, so cannot be a component of $C_{\Lambda_{11,7}}$. There are therefore no lines of types
$o_4,o_6,o_7,o_{10},o_{12}$, and $z=0$ is the unique $o_{11}$-line.
Hence $\RD(\Lambda_{11,7})=[1,q+1,q^2-1]$ and $\nuplane=[0,0,1,0]$.
It is inequivalent to the first six planes, completing the classification.
\end{proof}

\section{The disjoint list and the scope of the result}
The seven $o_4$-orbits and the seventeen $o_7$-orbits with no $o_4$-line
are disjoint by definition. Proposition~\ref{prop:o11-seven} adds just one
orbit. The classification therefore has $7+17+1=25$
orbits, proving Theorem~\ref{thm:main}. The representatives are collected in Table~\ref{tab:master}.

\begingroup
\small
\setlength{\tabcolsep}{5pt}
\renewcommand{\arraystretch}{1.2}
\begin{longtable}{r l c c c l}
\caption{The twenty-five $G$-orbits of planes in the set $\mathcal N$, as defined in (\ref{eqn:N}). The third column gives a representative for each orbit in matrix form, and the fourth column gives the rank distribution (RD) for each orbit. The one but last column contains the partial line orbit distributions (PLOD)
$\nuplane=[n_6,n_7,n_{11},n_{12}]$.}
\label{tab:master}\\
\toprule
No. & Label & Matrix rep & $\RD$ & PLOD & Reference\\
\midrule
\endfirsthead
\toprule
No. & Label & Matrix rep & $\RD$ & PLOD & Reference\\
\midrule
\endhead
\bottomrule
\endlastfoot

\multicolumn{6}{l}{\emph{Planes containing an $o_4$-line}}\\*
\addlinespace[1.5mm]
1 & $\Pi_{4,1}$ & $\begin{psmallmatrix}x&y&z\\0&0&0\\0&0&0\end{psmallmatrix}$ & $[q^2+q+1,0,0]$ & $[0,0,0,0]$ & \\
\addlinespace[2mm]
2 & $\Pi_{4,2}$ & $\begin{psmallmatrix}x&y&0\\z&0&0\\0&0&0\end{psmallmatrix}$ & $[2q+1,q^2-q,0]$ & $[q-1,0,0,0]$ & \\
\addlinespace[2mm]
3 & $\Pi_{4,3}$ & $\begin{psmallmatrix}x&y&0\\0&z&0\\z&0&0\end{psmallmatrix}$ & $[q+1,q^2,0]$ & $[0,q(q+1),0,0]$ & \\
\addlinespace[2mm]
4 & $\Pi_{4,4}$ & $\begin{psmallmatrix}x&y&0\\0&0&z\\0&0&0\end{psmallmatrix}$ & $[q+2,q^2-1,0]$ & $[0,q^2-1,0,0]$ & \\
\addlinespace[2mm]
5 & $\Pi_{4,5}$ & $\begin{psmallmatrix}x&y&z\\0&z&0\\0&0&0\end{psmallmatrix}$ & $[q+1,q^2,0]$ & $[q,q^2,0,0]$ & \\
\addlinespace[2mm]
6 & $\Pi_{4,6}$ & $\begin{psmallmatrix}x&y&0\\0&0&z\\z&0&0\end{psmallmatrix}$ & $[q+1,q,q^2-q]$ & $[0,1,0,0]$ & \\
\addlinespace[2mm]
7 & $\Pi_{4,7}$ & $\begin{psmallmatrix}x&y&z\\0&z&0\\z&0&0\end{psmallmatrix}$ & $[q+1,0,q^2]$ & $[0,0,0,0]$ & \\
\addlinespace[3mm]

\multicolumn{6}{l}{\emph{Non-full support planes containing an $o_7$-line and no $o_4$-line}}\\*
\addlinespace[1.5mm]
8 & $\Pi_{7,1}$ & $\begin{psmallmatrix}y&0&x\\z&y&0\\0&0&0\end{psmallmatrix}$ & $[2,q^2+q-1,0]$ & $[1,2q-1,q(q-1),0]$ & \\
\addlinespace[2mm]
9 & $\Pi_{7,2}$ & $\begin{psmallmatrix}y&0&x\\z&y+z&0\\0&0&0\end{psmallmatrix}$ & $[3,q^2+q-2,0]$ & $[0,3(q-1),(q-1)^2,0]$ & \\
\addlinespace[2mm]
10 & $\Pi_{7,3}$ & $\begin{psmallmatrix}y&z&x\\vz&y&0\\0&0&0\end{psmallmatrix}$ & $[1,q^2+q,0]$ & $[0,q+1,q^2-1,0]$ & \\
\addlinespace[2mm]
11 & $\Pi_{7,4}$ & $\begin{psmallmatrix}y&z&x\\0&y&z\\0&0&0\end{psmallmatrix}$ & $[1,q^2+q,0]$ & $[1,q,q^2,0]$ & \\
\addlinespace[3mm]

\multicolumn{6}{l}{\emph{Full-support rank-two constructions through $\ell_7$}}\\*
\addlinespace[1.5mm]
12 & $\Pi_{7,5}$ & $\begin{psmallmatrix}y&0&x\\z&y&0\\0&z&z\end{psmallmatrix}$ & $[1,2q,q^2-q]$ & $[0,1,0,0]$ & $(a)(i).1$\\
\addlinespace[2mm]
13 & $\Pi_{7,6}$ & $\begin{psmallmatrix}y&0&x\\0&y+z&z\\z&0&0\end{psmallmatrix}$ & $[1,3q-1,(q-1)^2]$ & $[0,2,0,1]$ & $(a)(i).2$\\
\addlinespace[2mm]
14 & $\Pi_{7,7}$ & $\begin{psmallmatrix}y&0&x\\z&y&0\\z&z&z\end{psmallmatrix}$ & $[1,2q-1,q^2-q+1]$ & $[0,1,0,0]$ & $(a)(i).3$\\
\addlinespace[2mm]
15 & $\Pi_{7,8}$ & $\begin{psmallmatrix}y&0&x\\z&y&0\\0&z&0\end{psmallmatrix}$ & $[1,2q,q^2-q]$ & $[0,1,1,0]$ & $(a)(ii).1$\\
\addlinespace[2mm]
16 & $\Pi_{7,9}$ & $\begin{psmallmatrix}y&0&x\\0&y+z&0\\z&0&0\end{psmallmatrix}$ & $[2,3q-2,(q-1)^2]$ & $[0,2,0,0]$ & $(a)(ii).2$\\
\addlinespace[2mm]
17 & $\Pi_{7,10}$ & $\begin{psmallmatrix}y&0&x\\z&y&0\\z&z&0\end{psmallmatrix}$ & $[1,3q-1,(q-1)^2]$ & $[0,2,1,0]$ & $(a)(ii).3$\\
\addlinespace[2mm]
18 & $\Pi_{7,11}$ & $\begin{psmallmatrix}y&0&x\\z&y&0\\0&0&z\end{psmallmatrix}$ & $[1,2q,q^2-q]$ & $[0,2,0,0]$ & $(a)(iii).1$\\
\addlinespace[2mm]
19 & $\Pi_{7,12}$ & $\begin{psmallmatrix}y&0&x\\0&y+z&0\\0&0&z\end{psmallmatrix}$ & $[1,3q,q(q-2)]$ & $[1,2,0,0]$ & $(a)(iv).2$\\
\addlinespace[2mm]
20 & $\Pi_{7,13}$ & $\begin{psmallmatrix}y&0&x\\0&y+z&0\\0&z&z\end{psmallmatrix}$ & $[1,3q,q(q-2)]$ & $[0,3,0,0]$ & $(a)(iv).3$\\
\addlinespace[2mm]
21 & $\Pi_{7,14}$ & $\begin{psmallmatrix}y+z&0&x\\0&y&0\\0&z&0\end{psmallmatrix}$ & $[2,q^2+q-1,0]$ & $[0,2q,0,q(q-1)]$ & $(b)(ii).1$\\
\addlinespace[2mm]
22 & $\Pi_{7,15}$ & $\begin{psmallmatrix}y&z&x\\0&y&0\\0&0&z\end{psmallmatrix}$ & $[1,2q,q^2-q]$ & $[1,1,0,0]$ & $(b)(iv).2$\\
\addlinespace[2mm]
23 & $\Pi_{7,16}$ & $\begin{psmallmatrix}y&z&x\\0&y&0\\0&z&z\end{psmallmatrix}$ & $[2,2q-1,q^2-q]$ & $[0,1,0,0]$ & $(b)(iv).3$\\
\addlinespace[3mm]

\multicolumn{6}{l}{\emph{No rank-two point outside $\ell_7$}}\\*
\addlinespace[1.5mm]
24 & $\Pi_{7,17}$ & $\begin{psmallmatrix}y&z&x\\vz&y&0\\0&0&z\end{psmallmatrix}$ & $[1,q,q^2]$ & $[0,1,0,0]$ & $\pi_v$ (\ref{eq:o7-rd-1qq2-rep}) \\
\addlinespace[3mm]

\multicolumn{6}{l}{\emph{The additional orbit through $\ell_{11}$}}\\*
\addlinespace[1.5mm]
25 & $\Pi_{11,1}$ & $\begin{psmallmatrix}x&y&0\\0&x&y\\z&0&-vz\end{psmallmatrix}$ & $[1,q+1,q^2-1]$ & $[0,0,1,0]$ & $\Lambda_{11,7}$\\
\addlinespace[1mm]

\end{longtable}
\endgroup

All entries of the PLOD $\nuplane$ in Table~\ref{tab:master} have now been justified
by Remark~\ref{rem:o4-counts}, Proposition~\ref{prop:o7-degenerate} and
Lemma~\ref{lem:selected-counts}, except the last two rows. For $\pi_v$,
the determinant is $z(y^2-vz^2)$. The residual quadratic has only the
$\fq$-rational zero $[1:0:0]$, which is already on $z=0$. Thus, the $\fq$-rational points of $\pi_v$ of rank at most two all lie on $\ell_7$, giving $[0,1,0,0]$.
For $\Lambda_{11,7}$ the same argument applied to $z(y^2-vx^2)$ gives the
line $\ell_{11}$ and one isolated rank-one point, giving $[0,0,1,0]$.

\begin{corollary}[Full-support sublist]
Exactly sixteen of the twenty-five orbits have full support:
$\Pi_{4,6},\Pi_{4,7}$, the twelve chosen cases in Table~\ref{tab:o7-12},
$\pi_v$, and $\Lambda_{11,7}$. The other nine have non-full support.
\end{corollary}
\begin{proof}
For \(\Pi_{4,1},\ldots,\Pi_{4,5}\), the supports are \((1,3)\), \((2,2)\), \((3,2)\), \((2,3)\), and \((2,3)\), respectively. Each \(\Pi_{7,i}\), for \(i=1,2,3,4\), has support variety of type \(\mathcal S_{1,2}\). The planes \(\Pi_{4,6}\) and \(\Pi_{4,7}\) have full support by construction, as do the twelve planes of Proposition~\ref{prop:o7-12}. Finally $\pi_v$ contains a rank-three
point, and in $\Lambda_{11,7}$ the rank-one point outside $\ell_{11}$
extends its first support to the whole first factor. Both therefore
have full support.
\end{proof}

\appendix
\begingroup
\renewcommand{\arraystretch}{0.9}
\setlength{\abovedisplayskip}{6pt plus 2pt minus 1pt}
\setlength{\belowdisplayskip}{6pt plus 2pt minus 1pt}
\setlength{\abovedisplayshortskip}{3pt plus 1pt}
\setlength{\belowdisplayshortskip}{4pt plus 1pt minus 1pt}
\section{Matrix transformations for the plane identifications}\label{app:equivalences}
For completeness, we record explicit transformations for all the nontrivial
identifications.

\begin{lemma}[Explicit equivalences]\label{lem:o7-explicit-equivalences}
Let $M_s$ and $M_t$ be two matrix representatives in
Table~\ref{tab:o7-22}. In each line below, the displayed matrices satisfy
\begin{equation}\label{eq:equivalence-identity}
A\,M_s(x,y,z)^\varepsilon B^{\mathsf T}
=M_t(x',y',z'),
\qquad
\begin{pmatrix}x'\\y'\\z'\end{pmatrix}
=C\begin{pmatrix}x\\y\\z\end{pmatrix},
\end{equation}
where $\varepsilon=1$ unless the word ``transpose'' is indicated. All the
matrices $A,B,C$ have determinant $\pm1$.
\end{lemma}

\begin{proof}
\setlength{\abovedisplayskip}{1pt plus 1pt}
\setlength{\belowdisplayskip}{1pt plus 1pt}
\setlength{\abovedisplayshortskip}{1pt}
\setlength{\belowdisplayshortskip}{2pt plus 1pt}
The following ten identities connect precisely the non-singleton classes of
Table~\ref{tab:o7-12}; each is checked by direct multiplication.

\noindent
$\mathbf{(b)(ii).1\sim(b)(iv).1}$:
\[
A=\begin{pmatrix}1&0&0\\0&1&1\\0&0&1\end{pmatrix},\quad
B=\begin{pmatrix}1&0&0\\0&1&0\\1&0&1\end{pmatrix},\quad
C=\begin{pmatrix}1&1&0\\0&1&1\\0&0&1\end{pmatrix}.
\]

\noindent
$\mathbf{(a)(iii).1\sim(a)(iv).1}$ (transpose):
\[
A=\begin{pmatrix}0&0&1\\1&0&0\\0&1&0\end{pmatrix},\quad
B=\begin{pmatrix}0&0&1\\0&1&0\\1&0&0\end{pmatrix},\quad
C=\begin{pmatrix}1&0&0\\0&0&1\\0&1&0\end{pmatrix}.
\]

\noindent
$\mathbf{(a)(iv).2\sim(b)(iii).1}$:
\[
A=I_3,\quad B=\operatorname{diag}(-1,-1,1),\quad
C=\begin{pmatrix}1&0&0\\0&-1&-1\\0&0&1\end{pmatrix}.
\]

\noindent
$\mathbf{(a)(i).2\sim(a)(iii).2}$:
\[
A=\begin{pmatrix}1&0&1\\0&1&0\\0&0&1\end{pmatrix},\quad B=I_3,\quad
C=\begin{pmatrix}1&0&0\\0&1&1\\0&0&1\end{pmatrix}.
\]

\noindent
$\mathbf{(a)(i).2\sim(a)(v).2}$:
\[
A=\begin{pmatrix}1&-1&1\\0&1&0\\0&0&1\end{pmatrix},\quad
B=\begin{pmatrix}1&0&0\\1&1&0\\0&0&1\end{pmatrix},\quad
C=\begin{pmatrix}1&0&-1\\0&1&1\\0&0&1\end{pmatrix}.
\]

\noindent
$\mathbf{(a)(ii).3\sim(b)(i).2}$:
\[
A=\begin{pmatrix}1&1&-2\\0&-1&1\\0&0&1\end{pmatrix},\quad
B=\begin{pmatrix}1&0&0\\1&-1&0\\0&0&1\end{pmatrix},\quad
C=\begin{pmatrix}1&0&-1\\0&1&-1\\0&0&1\end{pmatrix}.
\]

\noindent
$\mathbf{(a)(ii).3\sim(b)(ii).2}$:
\[
A=\begin{pmatrix}1&1&-2\\0&-1&1\\0&0&1\end{pmatrix},\quad
B=\begin{pmatrix}1&0&0\\1&-1&0\\0&0&1\end{pmatrix},\quad
C=\begin{pmatrix}1&0&0\\0&1&-1\\0&0&1\end{pmatrix}.
\]

\noindent
$\mathbf{(a)(iv).3\sim(b)(i).1}$:
\[
A=\operatorname{diag}(1,-1,1),\quad
B=\operatorname{diag}(-1,1,1),\quad
C=\begin{pmatrix}1&0&0\\0&-1&-1\\0&0&1\end{pmatrix}.
\]

\noindent
$\mathbf{(a)(iv).3\sim(a)(v).1}$ (transpose):
\[
A=\begin{pmatrix}0&0&1\\0&-1&0\\1&0&0\end{pmatrix},\quad
B=\begin{pmatrix}0&-1&1\\0&-1&0\\1&0&0\end{pmatrix},\quad
C=\begin{pmatrix}1&0&0\\0&0&1\\0&1&0\end{pmatrix}.
\]

\noindent
$\mathbf{(a)(ii).2\sim(b)(iii).2}$:
\[
A=\begin{pmatrix}1&0&1\\0&1&0\\0&0&1\end{pmatrix},\quad B=I_3,\quad
C=\begin{pmatrix}1&0&-1\\0&1&1\\0&0&1\end{pmatrix}.
\]
\vspace{0.2cm}

These identities give all the nontrivial mergers stated in
Table~\ref{tab:o7-12}.
\end{proof}

\subsection*{Identifications with the $o_{11}$ constructions}
\label{app:o11-identifications}
For an explicit verification of the six identifications in
Proposition~\ref{prop:o11-seven}, the following table gives transformations
in the convention of \eqref{eq:equivalence-identity}. The source is
$\Lambda_{11,j}$; a superscript $\mathsf T$ indicates that the source matrix
is transposed before multiplication. In the fifth row the target
$(b)(ii).2$ is identified with $(a)(ii).3$ by the identity above.
All determinants are nonzero for every $v\ne0$.
\begin{center}
\small
\setlength{\tabcolsep}{5pt}
\renewcommand{\arraystretch}{1.15}
\begin{tabular}{c c c c c}
\toprule Source & Target & $A$ & $B$ & $C$\\\midrule
$\Lambda_{11,1}$ & $\Pi_{7,4}$ & $I_3$ & $I_3$ & $\smallmat{0&0&1\\1&0&0\\0&1&0}$\\[1mm]
$\Lambda_{11,2}$ & $\Pi_{7,1}$ & $\smallmat{0&1&0\\1&0&0\\0&0&1}$ & $\smallmat{0&1&0\\1&0&0\\0&0&1}$ & $\smallmat{0&1&1\\1&0&0\\0&1&0}$\\[1mm]
$\Lambda_{11,3}^{\mathsf T}$ & $(a)(ii).1$ & $\smallmat{0&0&1\\0&1&0\\1&0&0}$ & $\smallmat{0&1&0\\1&0&0\\0&0&1}$ & $\smallmat{0&0&1\\0&1&0\\1&0&0}$\\[1mm]
$\Lambda_{11,4}$ & $\Pi_{7,2}$ & $\smallmat{1&0&0\\-1&1&0\\0&0&1}$ & $\smallmat{1&0&-1\\0&0&-1\\1&1&1}$ & $\smallmat{1&1&1\\1&0&0\\-1&-1&0}$\\[1mm]
$\Lambda_{11,5}^{\mathsf T}$ & $(b)(ii).2$ & $\smallmat{0&1&0\\0&0&1\\1&0&0}$ & $I_3$ & $\smallmat{0&0&1\\0&1&0\\1&0&0}$\\[1mm]
$\Lambda_{11,6}$ & $\Pi_{7,3}$ & $\smallmat{1&0&0\\0&v&0\\0&0&1}$ & $\smallmat{v&0&1\\0&1&0\\1&0&0}$ & $\smallmat{1&0&1\\v&0&0\\0&1&0}$\\[1mm]
\bottomrule
\end{tabular}
\end{center}
For example, in the last row the transformed source matrix is
$\smallmat{vx&y&x+z\\vy&vx&0\\0&0&0}$, which is exactly the matrix
of $\Pi_{7,3}$ with $(X,Y,Z)=(x+z,vx,y)$. Indeed, the equivalence holds for every nonsquare $v\in\mathbb{F}_q$.

\endgroup

\section*{Acknowledgements}
The first author is supported in part by the Slovenian Research and Innovation Agency (ARIS) under research project N1-0429. The second author is supported in part by the Slovenian Research and Innovation Agency (ARIS) under research program P1-0285 and research projects J1-50000, N1-0429, J1-70047, and N1-0481.


\begin{thebibliography}{99}
\bibitem{AlnajjarineLavrauw2025}
N. Alnajjarine and M. Lavrauw,
\emph{A classification of planes intersecting the Veronese surface over finite fields
of even order},
Des. Codes Cryptogr. \textbf{93} (2025), 267--296.

\bibitem{BambergPenttila2023}
J. Bamberg and T. Penttila,
\emph{Analytic Projective Geometry},
Cambridge University Press, Cambridge, 2023.

\bibitem{ByrneNeriRavagnaniSheekey2019}
E. Byrne, A. Neri, A. Ravagnani and J. Sheekey,
\emph{Tensor representation of rank-metric codes},
SIAM J. Appl. Algebra Geom. \textbf{3} (2019), 614--643.

\bibitem{Delsarte1978}
P. Delsarte,
\emph{Bilinear forms over a finite field, with applications to coding theory},
J. Combin. Theory Ser. A \textbf{25} (1978), 226--241.

\bibitem{Harris1992}
J. Harris,
\emph{Algebraic Geometry: A First Course},
Graduate Texts in Mathematics \textbf{133}, Springer-Verlag, New York, 1992.

\bibitem{HirschfeldThas2016}
J. W. P. Hirschfeld and J. A. Thas,
\emph{General Galois Geometries}, second edition,
Springer Monographs in Mathematics, Springer, London, 2016.

\bibitem{KoldaBader2009}
T. G. Kolda and B. W. Bader,
\emph{Tensor decompositions and applications},
SIAM Rev. \textbf{51} (2009), 455--500.

\bibitem{Landsberg2012}
J. M. Landsberg,
\emph{Tensors: Geometry and Applications},
Graduate Studies in Mathematics \textbf{128}, American Mathematical Society,
Providence, RI, 2012.

\bibitem{Lavrauw2013}
M. Lavrauw,
\emph{Finite semifields and nonsingular tensors},
Des. Codes Cryptogr. \textbf{68} (2013), 205--227.

\bibitem{LavrauwPopiel2020}
M. Lavrauw and T. Popiel,
\emph{The symmetric representation of lines in $\PG(\F^3\otimes\F^3)$},
Discrete Math. \textbf{343} (2020), 111775.

\bibitem{LavrauwPopielSheekey2020}
M. Lavrauw, T. Popiel and J. Sheekey,
\emph{Nets of conics of rank one in $\PG(2,q)$, $q$ odd},
J. Geom. \textbf{111} (2020), 36.

\bibitem{LavrauwPopielSheekey2022}
M. Lavrauw, T. Popiel and J. Sheekey,
\emph{Combinatorial invariants for nets of conics in $\PG(2,q)$},
Des. Codes Cryptogr. \textbf{90} (2022), 2021--2067.

\bibitem{LavrauwSheekey2015}
M. Lavrauw and J. Sheekey,
\emph{Canonical forms of $2\times3\times3$ tensors over the real field,
algebraically closed fields, and finite fields},
Linear Algebra Appl. \textbf{476} (2015), 133--147.

\bibitem{LavrauwSheekey2017}
M. Lavrauw and J. Sheekey,
\emph{Classification of subspaces in $\F^2\otimes\F^3$ and orbits in
$\F^2\otimes\F^3\otimes\F^r$},
J. Geom. \textbf{108} (2017), 5--23.

\bibitem{LavrauwSheekey2022}
M. Lavrauw and J. Sheekey,
\emph{The tensor rank of semifields of order 16 and 81},
Linear Algebra Appl. \textbf{643} (2022), 99--124.

\bibitem{Sheekey2019}
J. Sheekey,
\emph{MRD codes: constructions and connections},
in \emph{Combinatorics and Finite Fields: Difference Sets, Polynomials,
Pseudorandomness and Applications}, K.-U. Schmidt and A. Winterhof (eds.),
De Gruyter, Berlin, 2019, 255--286.
\end{thebibliography}
\end{document}